\documentclass[preprint,10pt]{elsarticle}
\usepackage{amsmath,amssymb,amsthm}
\usepackage{mathtools,lmodern,flafter,tikz,needspace}
\usepackage[margin=2.5cm]{geometry}
\usepackage[hidelinks]{hyperref}
\newtheorem{theorem}{Theorem}[section]
\newtheorem{lemma}[theorem]{Lemma}
\newtheorem{proposition}[theorem]{Proposition}
\newtheorem{corollary}[theorem]{Corollary}
\numberwithin{equation}{section}
\newcommand{\R}{\mathcal R}
\newcommand{\one}{\boldsymbol 1}
\hypersetup{pdftitle={Maximum adjacency spectral radius of graphs with given size and matching number}}

\tikzset{
  family diagram/.style={x=1cm,y=1cm,font=\small,line cap=round,line join=round},
  family clique/.style={draw=black!55,fill=black!6,line width=.55pt},
  family edge/.style={draw=black,line width=.65pt},
  family note/.style={font=\footnotesize,inner sep=1pt},
  family panel/.style={inner sep=1pt}
}

\begin{document}
\begin{frontmatter}
\title{Maximum adjacency spectral radius\\of graphs with given size and matching number}

\author{Pingchuan Ma}
\ead{2211180@tongji.edu.cn}
\author{Haiying Shan\corref{cor1}}
\ead{shan_haiying@tongji.edu.cn}
\author{Chaohui Chen}
\ead{cch956833210@163.com}
\affiliation{organization={
School of Mathematical Sciences, Key Laboratory of Intelligent Computing and Applications (Ministry of Education), Tongji University},
            city={Shanghai},
            postcode={200092},
            country={P.R. China}}
\cortext[cor1]{Corresponding author}
\nonumnote{This work was supported in part by the National Natural Science Foundation of China (No.~12271182).}

\begin{abstract}
For every pair of integers $m\ge\beta\ge2$, we determine which graph $G$ with
$m$ edges and matching number $\nu(G)=\beta$ has the largest adjacency spectral
radius. The extremal graph is unique up to isolated vertices.
For $m\le\binom{2\beta}{2}$, the extremal graph is $G_q^\ast\cup(\beta-\nu(G_q^\ast))K_2$, where $q=m-\beta$ and $(G_q^\ast)_{q\ge0}$ is an explicit family of connected graphs with perfect matchings. Each $G_q^\ast$ consists of a clique together with at most two mutually nonadjacent additional vertices; when there are two, at least one is a leaf.
For $\binom{2\beta}{2}<m\le\binom{2\beta+1}{2}$, the quasi-complete
graph is extremal. For larger $m$, one candidate, $H_{\beta,m}$, is
obtained by attaching leaves to a single vertex of $K_{2\beta}$. The other,
$L_{\beta,m}$, has a vertex cover of size $\beta$ that induces a clique. At most one
non-isolated vertex outside this cover has degree less than $\beta$.
In this range $L_{\beta,m}$ is extremal for $2\le\beta\le4$.
For each $\beta\ge5$, there is a unique integer $M_\beta$ such that
$H_{\beta,m}$ is extremal for $\binom{2\beta+1}{2}<m<M_\beta$ and $L_{\beta,m}$ for $m\ge M_\beta$.
We also characterize the extremal graphs when the matching number is at most
$\beta$ or at least $\beta$.
\end{abstract}

\end{frontmatter}

\section{Introduction and main results}
All graphs considered in this paper are finite, simple, and undirected. For a graph $G$, its order is
$|V(G)|$ and its size is $e(G)=|E(G)|$. The matching number $\nu(G)$ is the maximum number of pairwise vertex-disjoint
edges in $G$. Write $\rho(G)$ for the largest eigenvalue of its adjacency matrix $A(G)$. Its characteristic polynomial is $\phi_G(x)=\det(xI-A(G))$.
For a vertex $v$, write $d_G(v)$ for its degree and $N_G(v)$
and $N_G[v]$ for its open and closed neighbourhoods, respectively. For a fixed graph $G$, we abbreviate these to $d(v)$, $N(v)$ and $N[v]$. A vertex of degree one is called a leaf. For disjoint vertex sets $S,T$, let
$e(S,T)$ count the edges between them. Write $G\cup H$ for disjoint
union and $tF$ for the disjoint union of $t$ copies of $F$, with $0F$ the empty graph on zero vertices. The join $G\vee H$ is obtained from $G\cup H$ by adding
all edges between $V(G)$ and $V(H)$. A graph is extremal in a class if it has maximum spectral radius in that class. Throughout, extremal graphs are identified up to
isomorphism and the addition or deletion of isolated vertices.
Vectors are denoted by bold lowercase letters, and their entries by the corresponding letters with subscripts.

We fix the number of edges and allow the number of vertices to vary.
For integers $m\ge\beta\ge1$, let $\R_{=}(m,\beta)$ be the maximum of
$\rho(G)$ over all graphs with $m$ edges and matching number $\beta$.
For integers $m,\beta\ge1$, define $\R_{\le}(m,\beta)$ similarly, with $\nu(G)\le\beta$.
These maxima are attained, since a graph with $m$ edges and
no isolated vertices has at most $2m$ vertices.

The Brualdi--Hoffman problem asks which graphs with $m$ edges have the
largest adjacency spectral radius. Write $m=\binom d2+t$ with $0\le t<d$.
The quasi-complete graph $Q_m$ consists of $K_d$ and, if $t>0$, one
additional vertex adjacent to $t$ vertices of $K_d$. Brualdi and Hoffman
\cite{brualdihoffman1985} proved that $K_d$ is extremal when $t=0$ and
conjectured that $Q_m$ is extremal for every $m$. Rowlinson
\cite{rowlinson1988} proved the conjecture and established uniqueness up
to isolated vertices.

We consider the Brualdi--Hoffman problem with the matching number also
prescribed. For fixed size $m$ and matching number $\beta$, Zhai, Xue and
Liu \cite{zhai2022} determined the extremal graphs for the signless
Laplacian $D+A$, where $D$ is the degree matrix. Lei, Li and Wang
\cite{lei2023} asked the same question for $A_\alpha=\alpha D+(1-\alpha)A$
and determined the extremal graphs for $1/2\le\alpha<1$. The present paper
answers their question at $\alpha=0$ for every $m\ge\beta$.
The analogous adjacency problem with the order $n$ and matching number $\beta$
fixed was solved by Feng, Yu and Zhang \cite{feng2007}. At $n=3\beta+2$,
both $K_{2\beta+1}\cup(\beta+1)K_1$ and $K_\beta\vee(2\beta+2)K_1$
attain the maximum spectral radius $2\beta$.

The constraint $\nu(G)\le\beta$ is equivalent
to forbidding $(\beta+1)K_2$ as a subgraph. For fixed $\beta\ge2$ and
sufficiently large $m$, Zhang and Wang
\cite[Theorem~1.5]{zhangwang2026} proved a spectral upper bound and, when $\beta$ divides
$m-\binom\beta2$, characterized the unique graph attaining it. Chen and Li \cite{chenli2027} treated the nonzero
residue classes in the forbidden star-forest problem. For the forbidden
matching, Li, Liu and Zhang \cite[Theorem~1.14 and Table~1]{liliuzhang2026} characterized the
unique extremal graph for every sufficiently large $m$. Their graph has
matching number $\beta$, so their result also applies to $\nu(G)=\beta$
in that range. We determine the extremal graph for every feasible $m$,
including sizes for which the extremal graph is disconnected. For $\beta\ge5$ we show that a graph with a vertex cover of size $\beta$ that
induces a clique is extremal exactly from a certain size above
$\binom{2\beta+1}{2}$ on, and we bound this size.

\begin{figure}[!htb]
\centering
\begin{tikzpicture}[family diagram]
  \begin{scope}
    \path[family clique] (0,0) ellipse [x radius=1.04,y radius=.76];
    \node at (-.08,0) {$K_a$};
    \foreach \angle/\height in {38/.76,-38/-.76}{
      \coordinate (u) at ({1.04*cos(\angle)},{.76*sin(\angle)});
      \draw[family edge] (u) -- (1.86,\height);
      \fill (u) circle[radius=1.65pt] (1.86,\height) circle[radius=1.65pt];
    }
    \node[family panel] at (.40,-1.14) {(a) $K_a^\ast$};
  \end{scope}
  \begin{scope}[xshift=6.3cm]
    \path[family clique] (0,0) ellipse [x radius=1.05,y radius=.70];
    \node at (-.15,0) {$K_k$};
    \coordinate (v) at (2.02,-.10);
    \foreach \angle in {52,-48}{
      \coordinate (u) at ({1.05*cos(\angle)},{.70*sin(\angle)});
      \draw[family edge] (u) -- (v);
      \fill (u) circle[radius=1.65pt];
    }
    \foreach \height in {-.10,0,.10}
      \fill (.93,\height) circle[radius=.52pt];
    \coordinate (support) at ({1.05*cos(52)},{.70*sin(52)});
    \foreach \leaf in {-.10,.24,1.10}{
      \draw[family edge] (support) -- (\leaf,1.24);
      \fill (\leaf,1.24) circle[radius=1.65pt];
    }
    \node[family note] at (.67,1.24) {$\cdots$};
    \node[family note,anchor=west] at (1.32,1.24) {$p$ leaves};
    \fill (v) circle[radius=1.65pt];
    \node[family note,anchor=west] at (2.15,-.10) {$v$};
    \node[family note,anchor=north] at (2.05,-.29) {degree $r$};
    \node[family panel] at (.79,-1.14) {(b) $T(k,r,p)$};
  \end{scope}
\end{tikzpicture}
\caption{The graphs $K_a^\ast$ and $T(k,r,p)$.}
\label{fig:extremal-low}
\end{figure}
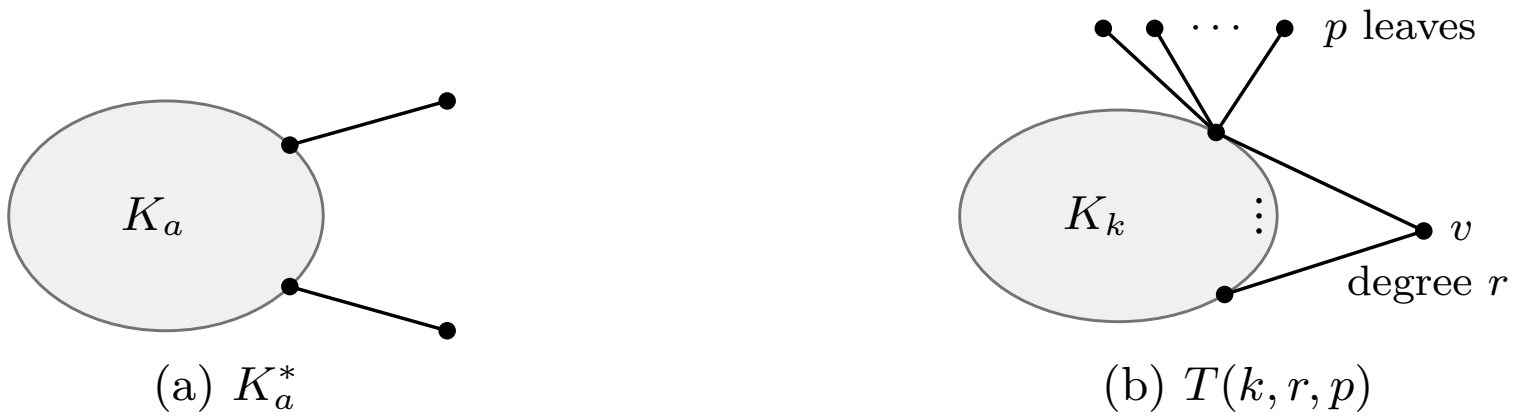

To describe the extremal graphs for $m\le\binom{2\beta}{2}$, we use the two constructions in Figure~\ref{fig:extremal-low}. Shaded ovals in both figures represent cliques.
For integers $k\ge2$, $1\le r\le k$ and $p\ge0$, start with $K_k$ and add a vertex
$v$ adjacent to exactly $r$ vertices of $K_k$. Attach $p$ leaves to one of
these $r$ vertices. Denote the resulting graph by $T(k,r,p)$.
For even $a\ge2$, write $K_a^\ast$ for the graph obtained from $K_a$ by attaching
one leaf to each of two distinct vertices.

For a connected graph $G$ with a perfect matching, write $q=e(G)-\nu(G)$.
If $G$ has order $2h$, then $q\le\binom{2h}{2}-h=2h(h-1)$.
Thus each such graph has order at least $2h_q$, where $h_q$ is the
least positive integer $h$ satisfying $q\le2h(h-1)$.
We now construct a graph $G_q^\ast$ of this order for each $q\ge0$.
Set $G_0^\ast=K_2$. For $q\ge1$, put $a=2h_q-2$.
Since $e(K_a)-\nu(K_a)=a(a-2)/2$, the difference
$s=q-a(a-2)/2$ satisfies $1\le s\le2a$ by the definition of $h_q$. Let
\begin{equation}\label{eq:surplus-candidate}
 G_q^\ast=\begin{cases}
  K_a^\ast,&s=1,\\
  T(a,s,1),&2\le s\le a-1,\\
  T(a+1,s-a+1,0),&a\le s\le2a.
 \end{cases}
\end{equation}
Each graph in \eqref{eq:surplus-candidate} has $2h_q$ vertices,
$q+h_q$ edges and a perfect matching. In $K_a^\ast$ take both pendant edges.
In $T(a,s,1)$ match the leaf to its neighbour and the added vertex to another
of its $s$ neighbours. In $T(a+1,s-a+1,0)$ match the added vertex to a
neighbour in $K_{a+1}$. The unused vertices of the clique can then be paired.
Hence $G_q^\ast$ attains the minimum order.

\begin{figure}[!htb]
\centering
\begin{tikzpicture}[family diagram]
  \begin{scope}
    \path[family clique] (0,0) ellipse [x radius=.88,y radius=.73];
    \node at (-.13,0) {$K_d$};
    \coordinate (v) at (1.85,0);
    \foreach \angle in {50,-48}{
      \coordinate (u) at ({.88*cos(\angle)},{.73*sin(\angle)});
      \draw[family edge] (u) -- (v);
      \fill (u) circle[radius=1.65pt];
    }
    \foreach \height in {-.10,0,.10}
      \fill (.76,\height) circle[radius=.52pt];
    \fill (v) circle[radius=1.65pt];
    \node[family note,anchor=north] at (1.91,-.23) {degree $t$};
    \node[family panel] at (.50,-1.30) {(a) $Q_m$};
  \end{scope}
  \begin{scope}[xshift=4.57cm]
    \path[family clique] (0,0) ellipse [x radius=.94,y radius=.73];
    \node at (-.09,0) {$K_{2\beta}$};
    \coordinate (support) at (.94,0);
    \foreach \height in {-.69,-.39,.39,.69}{
      \draw[family edge] (support) -- (2.12,\height);
      \fill (2.12,\height) circle[radius=1.65pt];
    }
    \foreach \height in {-.095,0,.095}
      \fill (2.12,\height) circle[radius=.48pt];
    \fill (support) circle[radius=1.65pt];
    \node[family note] at (1.73,1.02) {$m-\binom{2\beta}{2}$ leaves};
    \node[family panel] at (.55,-1.30) {(b) $H_{\beta,m}$};
  \end{scope}
  \begin{scope}[xshift=10.96cm]
    \path[family clique] (0,0) ellipse [x radius=.82,y radius=.98];
    \coordinate (partial) at (-1.70,.50);
    \coordinate (upper) at (2.12,.53);
    \coordinate (lower) at (2.12,-.49);
    \foreach \height in {.79,.24,-.21,-.79}{
      \draw[family edge] (0,\height) -- (upper) (0,\height) -- (lower);
    }
    \draw[family edge] (0,.79) -- (partial) -- (0,.24);
    \foreach \height in {.79,.24,-.21,-.79}
      \fill (0,\height) circle[radius=1.65pt];
    \foreach \point in {partial,upper,lower}
      \fill (\point) circle[radius=1.65pt];
    \foreach \height in {.45,.51,.57,-.44,-.50,-.56}
      \fill (0,\height) circle[radius=.48pt];
    \foreach \height in {-.05,.02,.09}
      \fill (2.12,\height) circle[radius=.48pt];
    \node at (-.39,-.26) {$K_a$};
    \node[family note,anchor=north] at (-1.70,.29) {degree $c$};
    \node[family note,anchor=north] at (2.12,-.67) {$b$ vertices};
    \node[family panel] at (.20,-1.30) {(c) $L_{a,b}^{c}$};
  \end{scope}
\end{tikzpicture}
\caption{The graphs $Q_m$, $H_{\beta,m}$ and $L_{a,b}^c$. The additional vertex in (a) or (c) is absent when $t=0$ or $c=0$, respectively.}
\label{fig:extremal-families}
\end{figure}
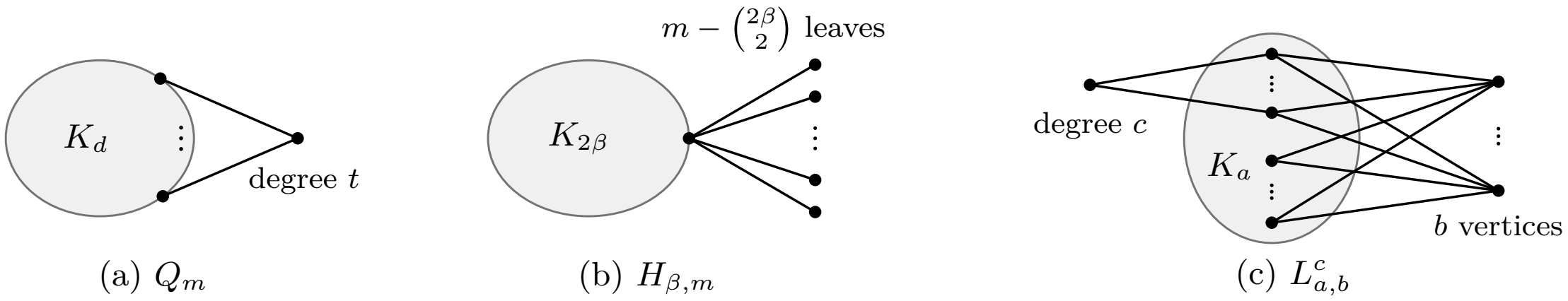

Figure~\ref{fig:extremal-families} shows $Q_m$ and the two families needed for larger $m$. For integers $a\ge2$, $b\ge0$ and $0\le c<a$, let $L_{a,b}^{c}$ be obtained
from $K_a\vee bK_1$ by adding, when $c>0$, one vertex whose
neighbourhood consists of $c$ vertices of $K_a$. For $m>\binom{2\beta+1}{2}$, define
\begin{align*}
 H_{\beta,m}&=K_1\vee\left(K_{2\beta-1}\cup
          \left(m-\binom{2\beta}{2}\right)K_1\right),\\
 L_{\beta,m}&=L_{\beta,b}^{c},\qquad
 m-\binom\beta2=\beta b+c,\quad0\le c<\beta.
\end{align*}
Each graph has $m$ edges and matching number $\beta$. In $H_{\beta,m}$ a
perfect matching of the clique has size $\beta$, and a matching using a
pendant edge can use at most $\beta-1$ further edges. In $L_{\beta,m}$
the clique is a vertex cover. Since $m-\binom\beta2>\beta^2$, we have
$b\ge\beta$, so the vertices of $K_\beta$ can be matched to distinct vertices
adjacent to the whole clique.
The graph $L_{\beta,m}$ coincides, up to isolated vertices, with $S_{\beta,m}$ in the notation of Li, Liu and Zhang \cite{liliuzhang2026}.

\begin{theorem}\label{thm:main}
Fix an integer $\beta\ge2$. For each integer $m\ge\beta$, let $G$ be a graph with $m$ edges and matching number $\beta$ that maximizes $\rho(G)$. Put $q=m-\beta$.
Up to isolated vertices, the following classification holds:
\renewcommand{\theenumi}{\roman{enumi}}
\renewcommand{\labelenumi}{\textup{(\theenumi)}}
\begin{enumerate}
\setlength{\itemsep}{3pt}
\setlength{\parsep}{0pt}
\item If $m\le\binom{2\beta}{2}$, then $G\cong G_q^\ast\cup(\beta-h_q)K_2$.
\item If $\binom{2\beta}{2}<m\le\binom{2\beta+1}{2}$, then $G\cong Q_m$.
\item The following classification holds for all $m>\binom{2\beta+1}{2}$.
\begin{enumerate}
\renewcommand{\labelenumii}{\textup{(\alph{enumii})}}
\setlength{\itemsep}{2pt}
\setlength{\parsep}{0pt}
\item If $2\le\beta\le4$, then $G\cong L_{\beta,m}$.
\item If $\beta\ge5$, there is a unique integer $M_\beta$ such that,
throughout this range of $m$,
\[
 G\cong
 \begin{cases}
  H_{\beta,m},&m<M_\beta,\\
  L_{\beta,m},&m\ge M_\beta.
 \end{cases}
\]
Moreover, $\frac{5\beta^2-3\beta}{2}+2\le M_\beta\le\frac{5\beta^2-\beta}{2}$.
\end{enumerate}
\end{enumerate}
\end{theorem}

The quasi-complete graph has matching number $\lfloor |V(Q_m)|/2\rfloor$:
when $t>0$, match its extra vertex to a neighbour in $K_d$, then take
$\lfloor(d-1)/2\rfloor$ edges of the remaining clique.
Thus $\nu(Q_m)=\beta$ precisely for
$\binom{2\beta-1}{2}<m\le\binom{2\beta+1}{2}$.
When $\binom{2\beta-1}{2}<m\le\binom{2\beta}{2}$, we have $h_q=\beta$, and
\eqref{eq:surplus-candidate} gives $G_q^\ast=Q_m$.

\begin{corollary}\label{cor:other-constraints}
Fix integers $\beta\ge2$ and $m\ge1$.
\renewcommand{\theenumi}{\roman{enumi}}
\renewcommand{\labelenumi}{\textup{(\theenumi)}}
\begin{enumerate}
\setlength{\itemsep}{3pt}
\setlength{\parsep}{0pt}
\item Among graphs $G$ with $m$ edges and $\nu(G)\le\beta$, the unique extremal graph is
$Q_m$ for $m\le\binom{2\beta+1}{2}$, and is the extremal graph in
Theorem~\ref{thm:main}\textup{(iii)} for $m>\binom{2\beta+1}{2}$.
\item If $m\ge\beta$, put $q=m-\beta$. Among graphs $G$ with $m$ edges and $\nu(G)\ge\beta$,
the unique extremal graph is $G_q^\ast\cup(\beta-h_q)K_2$ for
$m\le\binom{2\beta}{2}$, and $Q_m$ for $m>\binom{2\beta}{2}$.
\end{enumerate}
\end{corollary}

For $\beta=1$, every graph with $m\ge1$ edges and matching number one
is a star or a triangle, up to isolated vertices. Hence the unique
extremal graph is $K_3$ when $m=3$ and $K_{1,m}$ otherwise.

Section~\ref{sec:low} proves Theorem~\ref{thm:main}(i)--(ii).
For (i), Lemma~\ref{lem:surplus-reduction} reduces the problem to connected
graphs with a perfect matching and fixed $e(G)-\nu(G)$, and
Theorem~\ref{lc:thm:all-surplus} identifies the unique extremal graph in this class.
For (ii), we apply Rowlinson's theorem (Theorem~\ref{thm:rowlinson}).
In Section~\ref{sec:high}, we first allow $\nu(G)\le\beta$.
Lemma~\ref{lem:barrier} gives a partition used to reduce the extremal graphs
to $H_{\beta,m}$ and $L_{\beta,m}$. Lemma~\ref{lem:candidate-comparison}
compares their spectral radii. Both graphs have matching number $\beta$.

\section{Preliminaries}
By the Perron--Frobenius theorem, a connected graph $G$ has a positive
eigenvector $\boldsymbol x=(x_v)_{v\in V(G)}$ for $\lambda=\rho(G)$.
Such a vector is called a Perron vector, and its entries satisfy
$\lambda x_v=\sum_{w\in N_G(v)}x_w$.
More generally, every nonzero nonnegative eigenvector of an irreducible
nonnegative matrix is positive and corresponds to its spectral radius.
If $G$ is connected and has an edge, then $\rho(H)<\rho(G)$ for
every proper subgraph $H$ of $G$.
For a real symmetric matrix $M$, the Rayleigh principle gives
\begin{equation}\label{eq:rayleigh}
 \lambda_{\max}(M)=\max_{\boldsymbol{x}\ne\boldsymbol{0}}
       \frac{\boldsymbol{x}^{\mathsf T}M\boldsymbol{x}}{\boldsymbol{x}^{\mathsf T}\boldsymbol{x}}.
\end{equation}
In particular, $\lambda_{\max}(M)\le\lambda_{\max}(N)$ whenever
$N-M$ is positive semidefinite.

We use the following theorem of Rowlinson and bound of Hong.
\begin{theorem}\label{thm:rowlinson}
\cite{rowlinson1988} Let $G$ be an $m$-edge graph of maximum spectral radius, where $m\ge1$.
Then $G\cong Q_m$, up to isolated vertices.
\end{theorem}

\begin{lemma}\label{lem:hong}
\cite{hong1988} A connected graph $H$ with $e\ge1$ edges and $n$ vertices satisfies
$\rho(H)^2\le 2e-n+1$.
Equality holds if and only if $H$ is a complete graph or a star.
\end{lemma}

A graph $G$ is a \emph{threshold graph} if its vertices admit an ordering
$v_1,\ldots,v_n$ such that
$N(v_j)\setminus\{v_i\}\subseteq N(v_i)\setminus\{v_j\}$ whenever
$i<j$ \cite{csikvari2011}. Equivalently, for this ordering each edge
$v_iv_j$ with $i<j$ forces every pair $v_kv_\ell$ with
$k<\ell$, $k\le i$ and $\ell\le j$ to be an edge.
Throughout, the vertices of a threshold graph are taken in an ordering
with this property.

Write $\one$ for the all-ones column vector of the required dimension,
and $J_a=\one\one^{\mathsf T}$ for the $a\times a$ all-ones matrix.

For a connected graph $G$ with $n$ vertices and $m$ edges, write
$c(G)=m-n+1$ for its cyclomatic number.

\begin{lemma}\label{lem:general-leaves}
Let $H$ be a connected graph on $n\ge2$ vertices with $\ell$ leaves. Then
$\rho(H)^2-\rho(H)\le 2c(H)+\ell$.
\end{lemma}
\begin{proof}
Write $A=A(H)$. For a vertex $u$,
at most $\ell$ of the $n-1-d(u)$ vertices outside $N[u]$ have degree
one, and the others have degree at least two. Hence
\[
 (A^2\one-A\one)_u
 =2e(H)-2d(u)-\sum_{v\notin N[u]}d(v)
 \le 2e(H)-2n+2+\ell=2c(H)+\ell.
\]
Taking the inner product with a positive Perron vector
gives the result.
\end{proof}

Theorem~4.7 and Proposition~4.2 of Damnjanovi\'c \cite{damnjanovic2025} give
the following result for $4\le c\le130$. Combined with the same proposition,
Stevanovi\'c \cite[Theorem~1]{stevanovic2026} gives it for all $c\ge4$.
\begin{theorem}\label{lc:lem:E}
\cite{damnjanovic2025,stevanovic2026} Let $n\ge2$ and $c$ be integers with $4\le c\le\binom{n-1}{2}$. If $n\le c+2$,
then the unique connected graph of order $n$ and size $n-1+c$
of maximum spectral radius is
\[
 D_{n,c}:=K_1\vee\left[Q_c\cup(n-1-|V(Q_c)|)K_1\right].
\]
\end{theorem}

A partition $\pi=(V_1,\ldots,V_t)$ of $V(G)$ is \emph{equitable} if, for each
$i,j$, every vertex in $V_i$ has the same number $b_{ij}$ of neighbours in $V_j$.
Its \emph{quotient matrix} is $M_\pi=(b_{ij})_{1\le i,j\le t}$.
Every eigenvalue of $M_\pi$ is an eigenvalue of $A(G)$, and
$\rho(M_\pi)=\rho(G)$ when $G$ is connected.

If $z$ is a leaf of $F$ with neighbour $w$, Schwenk's recurrence \cite{schwenk1974} gives
\begin{equation}\label{eq:pendant-vertex}
 \phi_F(x)=x\phi_{F-z}(x)-\phi_{F-\{z,w\}}(x).
\end{equation}

For distinct $u,v\in V(G)$, the \emph{Kelmans transformation} from $v$ to $u$
gives the graph $G_u^v$ by replacing $vw$ with $uw$ for each
$w\in N_G(v)\setminus N_G[u]$. It preserves the number of edges and does
not increase the matching number \cite{csikvari2011}.

\section{The range \texorpdfstring{$m\le\binom{2\beta+1}{2}$}{m <= binomial(2 beta+1,2)}}\label{sec:low}
For each integer $q\ge0$, let $\mathcal C_q$ consist of the connected graphs $G$
with a perfect matching and $e(G)-\nu(G)=q$. This class contains $G_q^\ast$.
A member of order $2h$ has $q+h$ edges, so connectedness gives $2h-1\le q+h$.
Thus $h\le q+1$, and $\mathcal C_q$ is finite up to isomorphism.

\begin{lemma}\label{lem:surplus-reduction}
Let $q\ge0$ and $\beta\ge1$ be integers, and suppose every extremal graph in
$\mathcal C_q$ is isomorphic to $H$, where $|V(H)|=2h$ and $h\le\beta$.
If $e(G)=\beta+q$ and $\nu(G)\ge\beta$, then
$\rho(G)\le\rho(H)$, with equality if and only if
$G\cong H\cup(\beta-h)K_2$, up to isolated vertices.
\end{lemma}
\begin{proof}
Choose a component $G'$ with $\rho(G')=\rho(G)$ and a maximum matching $M$
of $G'$. Attach one leaf to each of the $t$ vertices left unmatched by $M$.
This gives a perfect matching, increases both $e$ and $\nu$ by $t$, and
strictly increases the spectral radius if $t>0$.
Since $e-\nu$ is nonnegative and additive over components,
$e(G')-\nu(G')\le e(G)-\nu(G)\le q$.
If $e(G')-\nu(G')<q$, repeatedly attach pendant paths of length two
until $e-\nu=q$. Each such attachment preserves a perfect matching,
increases $e-\nu$ by one, and strictly increases the spectral radius.
The final graph $\widetilde G$ lies in $\mathcal C_q$, so
$\rho(G)=\rho(G')\le\rho(\widetilde G)\le\rho(H)$.
Equality forces $\widetilde G=G'\cong H$, since every attachment
strictly increases the spectral radius. The component $G'$ then accounts
for the entire difference $e(G)-\nu(G)=q$. Thus the edges in each other component form a
matching, so each such component with an edge is $K_2$. Counting edges gives exactly $\beta-h$ such components.
Conversely, the stated graph attains $\rho(H)$.
\end{proof}

\begin{lemma}\label{lc:lem:leaf-removal}
Let $G$ be a connected graph of order $n\ge4$ with a perfect matching.
Put $\lambda=\rho(G)$. The leaves have distinct neighbours.
Deleting all leaves gives a connected graph $G'$. We have
\begin{equation}\label{lc:eq:all-leaves}
 \lambda-1/\lambda\le\rho(G').
\end{equation}
\end{lemma}
\begin{proof}
A perfect matching contains every pendant edge, so the leaves have
distinct neighbours. These neighbours are nonleaves because $G$ is
connected and $n\ge4$. Thus $G'$ is connected, has order at least $n/2$
and has the same cyclomatic number as $G$. Let $\boldsymbol x>0$ be a Perron vector of $G$.
For a leaf $v$ with neighbour $w$, the eigenvalue equation gives
$x_v=x_w/\lambda$. Each vertex of $G'$ has at most one leaf neighbour in $G$. Thus the
restriction $\boldsymbol{x}'$ to $V(G')$ satisfies
$(\lambda-1/\lambda)\boldsymbol{x}'\le A(G')\boldsymbol{x}'$
entrywise. Taking the scalar product with $\boldsymbol{x}'$ and applying
\eqref{eq:rayleigh} gives \eqref{lc:eq:all-leaves}.
\end{proof}

We begin with the minimum order for the case $s=1$ in \eqref{eq:surplus-candidate}.
\begin{lemma}\label{lc:thm:first}
Let $a\ge4$ be even, and let $G$ maximize the spectral radius among
connected graphs of order $a+2$ and size $\binom a2+2$ with a perfect
matching. Then $G\cong K_a^\ast$.
\end{lemma}
\begin{proof}
Let $\boldsymbol{x}>0$ be a Perron vector of $G$, and put
$\lambda=\rho(G)$. Then $\lambda\ge\rho(K_a^\ast)>a-1$, since $K_a^\ast$ properly
contains $K_a$. Let $\ell$ be the number of leaves in $G$.
Since $c(G)=\binom{a-1}{2}$, Lemma~\ref{lem:general-leaves} gives
$(a-1)(a-2)<\lambda^2-\lambda\le(a-1)(a-2)+\ell$.
Thus $G$ has a leaf. Three or more leaves would allow at most
$\binom{a-1}{2}+3<\binom a2+2$ edges. If there are two leaves, the
other $a$ vertices span $\binom a2$ edges and form $K_a$. The leaves
have distinct neighbours by Lemma~\ref{lc:lem:leaf-removal}, so $G\cong K_a^\ast$.

Suppose $v$ is the only leaf, with neighbour $w$. If $d_G(w)=2$, then $G-\{v,w\}$ has $a$ vertices and
$\binom a2$ edges, so it is $K_a$. Let $z$ be the neighbour of $w$ in
$K_a$, and take $u\in V(K_a)\setminus\{z\}$. The eigenvalue equations at $z$ and $u$ give
$x_z=x_u+x_w/(\lambda+1)$. The equations at $v$ and $w$ give $\lambda x_w=x_z+x_w/\lambda$.
Substitution yields $x_u=(\lambda-1/\lambda-1/(\lambda+1))x_w>x_w$,
since $\lambda>3$. Replacing the edge $wv$
by $uv$ therefore strictly increases the Rayleigh quotient of $\boldsymbol{x}$,
and hence the spectral radius by \eqref{eq:rayleigh}. The new graph is
connected and has the perfect matching formed by $uv$,
$wz$ and a perfect matching of the remaining $a-2$ vertices of $K_a$.
This contradicts the maximality of $G$.

Now let $d_G(w)\ge3$. Deleting $v$ gives a graph
$H$ with minimum degree at least two and $c(H)=\binom{a-1}{2}$.
Set $b=a-1$. By Lemma~\ref{lem:general-leaves}, $\rho(H)^2-\rho(H)\le b(b-1)$,
so $\rho(H)\le b$. We compare $\lambda-b$ with $\rho(K_a^\ast)-b$.

Let $\boldsymbol y$ be the restriction of $\boldsymbol x$ to $H$.
Since $x_v=x_w/\lambda$ and $\rho(H)\le b$, the eigenvalue equations of $G$
at the vertices of $H$ and the Rayleigh principle give
\[
 (\lambda-b)\|\boldsymbol y\|^2
 \le\lambda\|\boldsymbol y\|^2-\boldsymbol y^{\mathsf T}A(H)\boldsymbol y
 =x_w^2/\lambda.
\]
The equation at $w$ gives $(\lambda-1/\lambda)x_w=\sum_{z\in N_H(w)}x_z$.
By Cauchy--Schwarz, the square of this sum is at most
$a(\|\boldsymbol y\|^2-x_w^2)$. Consequently, since $\lambda>b$,
\[
 \lambda-b\le\frac{a}{\lambda[(\lambda-1/\lambda)^2+a]}
 <\frac{a}{b[(b-1/b)^2+a]}.
\]
On $K_a^\ast$ use the trial vector equal to one on the clique
and $1/b$ on each leaf. Its Rayleigh quotient gives
\[
 \rho(K_a^\ast)-b\ge\frac{2b}{ab^2+2}>
 \frac{a}{b[(b-1/b)^2+a]}.
\]
Indeed, on clearing denominators the last inequality reduces to
$2b^2[(b-1/b)^2+a]-a(ab^2+2)=b(b-2)(b+1)^2>0$.
This contradicts $\lambda\ge\rho(K_a^\ast)$.
\end{proof}

The candidates $G_q^\ast=T(k,r,p_0)$ have parameters satisfying
\begin{equation}\label{lc:eq:target-ranges}
 \begin{cases}
 k\text{ is even},\quad p_0=1,\quad2\le r\le k-1,\\
 k\text{ is odd},\quad p_0=0,\quad1\le r\le k.
 \end{cases}
\end{equation}

Replacing one of the $r$ edges to the clique by two pendant edges
increases the order by two.
\begin{lemma}\label{lc:lem:near}
Let $(k,r,p_0)$ satisfy \eqref{lc:eq:target-ranges}, with $r\ge2$.
If $k\ge8$ and $1\le j\le r-1$, then
\[
 \rho(T(k,r-j,p_0+2j))<\rho(T(k,r,p_0)).
\]
The same inequality holds for $j=1$ when $5\le k\le7$ and $r<k$.
\end{lemma}
\begin{proof}
For $1\le d\le r$, put $p_d=p_0+2(r-d)$ and $G_d=T(k,d,p_d)$.
We compare $G_d$ and $G_{d+1}$ for $1\le d<r$ when $k\ge8$;
for $5\le k\le7$ only $d=r-1$ is needed.
Let $\boldsymbol{x}>0$ be a Perron vector of $G_d$, with spectral radius
$\mu=\rho(G_d)>k-1$. Denote by $u$ the vertex of $K_k$ to which
the $p_d$ leaves are attached, by $v$ the added vertex adjacent to $d$
vertices of $K_k$, and by $w$ a vertex of $K_k$ not adjacent to $v$.
Subtract the eigenvalue equation at another vertex $z$ of $K_k$ from
the one at $u$. For $z$ adjacent to $v$ this gives
$(\mu+1)(x_u-x_z)=p_dx_u/\mu$. For $z$ not adjacent to $v$ there is
one more term, $x_v$, on the right. Thus $x_u$ is the largest entry at a
vertex of $K_k$. Taking $z=w$ and using the eigenvalue equation at $v$ gives
\[
 (\mu+1)(x_u-x_w)=x_v+\frac{p_dx_u}{\mu},\qquad
 \mu x_v=\sum_{z\in N(v)}x_z\le d x_u .
\]
Hence $x_w/x_u>1-(d+p_d)/[k(k-1)]$. We check that this lower
bound is at least $3/4$. For even $k\ge8$, $r\le k-1$ and
$d+p_d=2r-d+1\le2k-2\le k(k-1)/4$. For odd $k\ge9$,
$d+p_d=2r-d\le2k-1\le k(k-1)/4$. Finally, for $5\le k\le7$
we have $d=r-1$ and $r<k$, so $d+p_d=r+1+p_0\le k+p_0
\le k(k-1)/4$. Thus $x_w>3x_u/4$ throughout.

The graph $G_{d+1}$ is obtained from $G_d$ by deleting two leaves
at $u$ and adding the edge $vw$. Each deleted vertex has
Perron coordinate $x_u/\mu$. On $G_{d+1}$, take the vector $\boldsymbol{y}$
obtained from $\boldsymbol{x}$ by deleting these two coordinates and changing
the coordinate at $v$ from $x_v$ to $x_v+x_w/\mu$, leaving the others unchanged.
Deleting the two leaves contributes $-2x_u^2/\mu$ to the Rayleigh
difference below, while adding $vw$ and changing the coordinate at $v$
contribute $2x_vx_w$ and $x_w^2/\mu$, respectively.
Since $\mu x_v\ge x_u$, we obtain
\[
 \boldsymbol{y}^{\mathsf T}A(G_{d+1})\boldsymbol{y}-\mu\|\boldsymbol{y}\|^2 =\frac{2\mu x_vx_w+x_w^2-2x_u^2}{\mu} \ge\frac{2x_ux_w+x_w^2-2x_u^2}{\mu} >\frac{x_u^2}{16\mu}>0.
\]
By the Rayleigh principle, $\rho(G_{d+1})>\mu$.
Iterating from $d=r-j$ through $d=r-1$ proves the lemma.
\end{proof}

We now treat $0\le q\le24$. Write $K_j^-$ for $K_j$ with one edge deleted ($j\ge2$).

\begin{lemma}\label{lc:thm:q24}
For every integer $0\le q\le24$, the unique graph of maximum spectral
radius in $\mathcal C_q$ is $G_q^\ast$.
\end{lemma}
\begin{proof}
Write $n_0=2h_q$, $c_0=q-h_q+1$ and $\lambda_0=\rho(G_q^\ast)$.
An extremal graph $G$ in $\mathcal C_q$ has order $n_0+2j$ for some $j\ge0$, cyclomatic
number $c_0-j$ and spectral radius $\lambda\ge\lambda_0$.
For $q=0,1$, connectedness gives $h_q+j\le q+1$, leaving only
$K_2,P_4$, respectively. For $q=4,12,24$, the complete graph $G_q^\ast$
attains Hong's bound $\lambda^2\le2q+1$ (Lemma~\ref{lem:hong}). Equality characterizes it,
since the only star with a perfect matching is $K_2$.

At the minimum order $n_0$, the quasi-complete candidates are unique by
Theorem~\ref{thm:rowlinson}, and $K_4^\ast,K_6^\ast$ are unique by
Lemma~\ref{lc:thm:first}. For the remaining values $q\in\{6,7,14,15,16,17\}$,
the candidate is $D_{n_0,c_0}$ with $c_0\ge4$ and $n_0\le c_0+2$,
so Theorem~\ref{lc:lem:E} gives uniqueness.
Now suppose $j\ge1$ and $q\notin\{0,1,4,12,24\}$. Then $G_q^\ast$ properly
contains a triangle, so $\lambda\ge\lambda_0>2$.

Delete the $\ell$ leaves of $G$ to obtain $H$, and put $N=|V(H)|$.
We show that
\begin{equation}\label{lc:eq:short-core}
 N\le2\lambda-1\quad\Longrightarrow\quad
 \lambda^2-\lambda<2(c_0-j)+2 .
\end{equation}
Fix a perfect matching $M$ and a Perron vector $\boldsymbol x$ with maximum entry $x_u=1$.
No leaf can attain the maximum, since its coordinate is its neighbour's
coordinate divided by $\lambda>2$. We claim that $u$ is adjacent to every
other nonleaf. Otherwise take a nonleaf $v$ not adjacent to $u$ and an
incident edge $vw\notin M$. Replace $vw$ by $uv$, using $uw$ instead if
$vw$ is a bridge and $v$ lies in the component of $u$ in $G-vw$.
In the latter case $u$ and $w$ lie in different components of $G-vw$, so $uw\notin E(G)$.
In either case the graph stays connected and retains $M$. The Rayleigh
quotient cannot decrease, since $x_u$ is maximal.
Equality of the spectral radii would force the old vector to satisfy the new
equation at $u$, although its neighbour sum has strictly increased.
This contradicts the maximality of $G$.

Suppose $N\le2\lambda-1$ and $v\ne u$ is a leaf of $H$.
Its only neighbour in $H$ is $u$. Since $v$ was a nonleaf in $G$, it also
has a leaf neighbour $w$, unique by Lemma~\ref{lc:lem:leaf-removal}.
The equations on the pendant path $uvw$ give $x_v=(\lambda-1/\lambda)^{-1}$.
If $u$ has no leaf neighbour, let $ua\in M$. Every pendant edge belongs
to $M$, so $a$ has no leaf neighbour. As $a$ is a nonleaf, it has a
neighbour other than $u$ in $H$. This neighbour is adjacent to $u$ and
hence has coordinate at least $1/\lambda$. Thus
$x_a\ge(1+1/\lambda)/\lambda>x_v$. Moving $w$ from $v$ to $a$ increases
the spectral radius and replaces $ua,vw$ in $M$ by $uv,aw$.
If $u$ has a leaf $z$, the coordinates on $H-u$ sum to
$\lambda-1/\lambda$ by the equation at $u$. Their largest value $x_a$ satisfies
\[
 x_a\ge\frac{\lambda-1/\lambda}{N-1}
 \ge\frac{\lambda+1}{2\lambda}>\frac{\lambda x_v}{2}>x_v .
\]
Hence $a\ne v$. Let $G'=(G-\{v,w\})+za$.
It is connected, has one fewer edge than $G$, and has perfect matching
$M\setminus\{vw\}$. Thus $G'\in\mathcal C_q$.
Let $\boldsymbol y$ be the restriction of $\boldsymbol x$ to $V(G')$.
Since $x_z=1/\lambda$ and $uv$ is the only edge of $G$ from $\{v,w\}$ to $V(G')$,
\[
 \boldsymbol y^{\mathsf T}A(G')\boldsymbol y-\lambda\|\boldsymbol y\|^2
 =-x_v+\frac{2x_a}{\lambda}>0.
\]
Thus $\rho(G')>\lambda$. Both cases contradict the maximality of $G$. Moreover, $\rho(H)\ge\lambda-1/\lambda>1$
gives $N\ge3$, so $u$ also has at least two neighbours in $H$.
Thus $H$ has no leaves. Lemmas~\ref{lem:general-leaves} and~\ref{lc:lem:leaf-removal}
now give
\[
 \lambda^2-\lambda-2
 <(\lambda-1/\lambda)^2-(\lambda-1/\lambda)
 \le\rho(H)^2-\rho(H)\le2c(H)=2(c_0-j),
\]
which proves \eqref{lc:eq:short-core}.

Put $L=\lambda_0^2-\lambda_0$. First suppose that $9\le q\le11$,
$14\le q\le17$, or $19\le q\le23$. In these cases,
$G_q^\ast=T(k,r,p_0)$ with $5\le k\le7$ and $2\le r<k$.
Here $n_0=k+1+p_0$ and
$2c_0=(k-1)(k-2)+2r-2$. Put $b=k-1$ and $t=k/(2k-3)$.
The trial vector equal to one on the clique, $t$ on the added vertex
and zero elsewhere has Rayleigh quotient $b+\delta=(kb+2rt)/(k+t^2)$.
Using $2r=(2b-1+t)\delta+bt$ and $2bt=k+t$, we obtain
\[
 L-(2c_0-2)\ge(b+\delta)(b+\delta-1)-(2c_0-2)
 =(\delta-t/2)^2+4-(k+t)/2-t^2/4>0.
\]
The last inequality follows because $k\le7$ and $t\le5/7$ give
$4-(k+t)/2-t^2/4\ge3/196$. Now Lemma~\ref{lem:general-leaves} gives
$\ell\ge2j-1$, so $N\le n_0+1\le2\lambda-1$ since
$\lambda>k-1\ge h_q+1$. By \eqref{lc:eq:short-core}, $j\ge2$
would give $L<2c_0-2$. For $j=1$, the order $n=n_0+2$ of $G$ satisfies $n\le(c_0-1)+2$ and $c_0-1\ge4$.
Here $D_{n,c_0-1}=T(k,r-1,p_0+2)$, so Theorem~\ref{lc:lem:E} and
Lemma~\ref{lc:lem:near} give $\lambda\le\rho(D_{n,c_0-1})<\lambda_0$.

It remains to consider $q=2,3,5,6,7,8,13,18$. Here $L\ge2c_0$,
with equality only for $G_3^\ast=K_4^-$, where $\lambda_0=(1+\sqrt{17})/2$.
For $q=2,5,8,13,18$, respectively, take $b=2,3,4,5,6$.
Then $b(b-1)=2c_0$, and $G_q^\ast$ properly contains $K_{b+1}$.
For $q=6,7$, let $z_q$ be the positive root of $x^2-x=2c_0$.
Since $2c_0=8,10$, respectively, $z_6$ and $z_7$ both exceed $3$.
By \eqref{eq:pendant-vertex}, $\phi_{G_6^\ast}(z_6)=7-11z_6<0$
and $\phi_{G_7^\ast}(z_7)=20(3-z_7)<0$, so $\lambda_0>z_q$ and hence $L>2c_0$.
For each of these eight values of $q$ except $q=3$, we have
$L>2c_0$, so Lemma~\ref{lem:general-leaves} gives $\ell\ge2j+1$.
Moreover, $\lambda_0>b\ge h_q$ for $q=2,5,8,13,18$ and
$\lambda_0>z_q>3=h_q$ for $q=6,7$.
Hence $N\le2h_q-1<2\lambda-1$.
For $q=3$, $\ell\ge2j$ and $N\le4<2\lambda_0-1$.
In either event \eqref{lc:eq:short-core} gives $L<2c_0-2j+2\le2c_0$,
the desired contradiction.
\end{proof}

\begin{lemma}\label{lem:pendant-resolvent}
For integers $k\ge3$ and $p\ge0$, let $F=T(k-1,k-2,p)$. Put $u_j(x)=x^2-(j-3)x-2(j-2)$ for $j\ge2$
and $f_{k,p}(x)=x(x+1)u_k(x)-p\,u_{k-1}(x)$.

For $x>\rho(K_k^-)$, we have $\rho(F)<x$ if and only
if $f_{k,p}(x)>0$.
Moreover, $x\ge k-1-1/(k-1)$ implies $x>\rho(K_k^-)$.
\end{lemma}
\begin{proof}
For $j\ge3$, partition $K_j^-$ into the two endpoints of the deleted edge
and the remaining vertices, in that order. For this partition $\pi_j$,
\[
 M_{\pi_j}=\begin{pmatrix}0&j-2\\2&j-3\end{pmatrix},
 \qquad \det(xI-M_{\pi_j})=u_j(x).
\]
Vectors supported on a single cell and summing to zero give the remaining eigenvalues,
one $0$ and $j-3$ copies of $-1$. Hence $\phi_{K_j^-}(x)=x(x+1)^{j-3}u_j(x)$.
This also holds for $j=2$ and $x>0$, since $u_2(x)=x(x+1)$.

In $F=T(k-1,k-2,p)$, the $(k-1)$-clique and the added vertex induce $H=K_k^-$.
Thus $F$ is obtained by attaching $p$ leaves to a common neighbour $w$
of the ends of the missing edge in $H$.
Since $H-w\cong K_{k-1}^-$, iterating \eqref{eq:pendant-vertex} gives, for $x>0$,
\[
 \phi_F(x)=x^p\phi_H(x)-p x^{p-1}\phi_{H-w}(x)
 =x^p(x+1)^{k-4} f_{k,p}(x),
\]
also for $p=0$. Since $F-w\cong(H-w)\cup pK_1$, interlacing bounds the
second largest eigenvalue of $F$ by $\rho(H-w)<\rho(H)$. Hence $f_{k,p}(x)$ has
the sign of $x-\rho(F)$ for $x>\rho(H)$. Finally, $\rho(H)$ is the
unique positive root of $u_k$, and $u_k(t)=(k-2)^2/(k-1)^2>0$ at
$t=k-1-1/(k-1)>0$. Hence $t>\rho(H)$.
\end{proof}

To exclude graphs of order greater than $a+2$ when $G_q^\ast=K_a^\ast$,
we need a bound on the spectral radius of a competing graph after its leaves are deleted.
\begin{lemma}\label{lc:lem:dense}
Let $a\ge8$ be even. Every connected graph $H$ of order $a+1$
and size $\binom a2$ satisfies $\rho(H)< a-1-1/(a-1)$.
\end{lemma}
\begin{proof}
Put $b=a-1$ and $y=b-1/b$. If $H$ has no leaves, then
$2c(H)=b(b-1)-2$. Since $y^2-y=b(b-1)-2+1/b+1/b^2$,
Lemma~\ref{lem:general-leaves} yields $\rho(H)<y$.

If $H$ had two or more leaves, its size would be at most
$\binom{a-1}{2}+2<\binom a2$.
Thus it remains to consider one leaf. Deleting it leaves $K_a$ with
one missing edge $uz$. Attaching the leaf at a common neighbour of $u$ and $z$
gives $T(a-1,a-2,1)$. If the leaf is attached at an endpoint instead, say $u$, choose
$w\in V(K_a^-)\setminus\{u,z\}$.
For a Perron vector $\boldsymbol x$ of $H$, move the leaf to $w$ if $x_w\ge x_u$.
Otherwise replace $wz$ by $uz$. Each operation produces a copy of $T(a-1,a-2,1)$
and does not decrease the Rayleigh quotient.

By Lemma~\ref{lem:pendant-resolvent}, it suffices to show $f_{a,1}(y)>0$.
Here $u_a(y)=(1-1/b)^2$, $u_{a-1}(y)=u_a(y)+y+2<b+3$, and
$y(y+1)>b^2$ for $b\ge7$. Thus $f_{a,1}(y)>(b-1)^2-(b+3)>0$.
\end{proof}

\begin{theorem}\label{lc:thm:global-first}
Let $a\ge2$ be even, put $q=a(a-2)/2+1$, and let $G$ be an
extremal graph in $\mathcal C_q$. Then $G\cong K_a^\ast$.
\end{theorem}
\begin{proof}
For $a=2,4,6$, Lemma~\ref{lc:thm:q24} applies with $q=1,5,13$. Assume
$a\ge8$, and let $G\in\mathcal C_q$ have order $2h$. Since $q+h\le h(2h-1)$, we have $h\ge h_q=a/2+1$.
The case $h=h_q$ is covered by Lemma~\ref{lc:thm:first}. Write $h=a/2+1+t$ with $t\ge1$, and suppose
that $\lambda=\rho(G)\ge\rho(K_a^\ast)>a-1$. Put
$c=c(G)=q-h+1=\binom{a-1}{2}-t$.
If $G$ has $\ell$ leaves, then Lemma~\ref{lem:general-leaves} gives
$2t-\ell\le(a-1)(a-2)-(\lambda^2-\lambda)<0$, so $\ell\ge2t+1$.
The graph $G'$ obtained by deleting all leaves
is connected, has order $2h-\ell\le a+1$ and satisfies
$c(G')=c\le\binom{a-1}{2}-1$. Add leaves until $G'$ has $a+1$
vertices. As this preserves $c$, the enlarged graph has $a+c\le\binom a2$
edges. We can now add missing edges until the size is $\binom a2$.
The resulting connected graph $H$ contains $G'$, so
\eqref{lc:eq:all-leaves} and Lemma~\ref{lc:lem:dense} give
\[
 \lambda-\frac1\lambda\le\rho(G')\le\rho(H)< a-1-\frac1{a-1}.
\]
This contradicts $\lambda>a-1$, so every larger order is excluded.
\end{proof}

Apart from $K_2$ and the graphs $K_a^\ast$, every $G_q^\ast$ belongs
to the family $T(k,r,p_0)$ with parameters satisfying \eqref{lc:eq:target-ranges}.
When $k$ is odd and $r=k$, this gives $K_{k+1}$.
For $r<k$, we use the following estimate to bound the spectral radius
of a competing graph after its leaves are deleted.

\begin{lemma}\label{lc:lem:far}
In \eqref{lc:eq:target-ranges}, assume $k\ge8$, and put
$p=2r+p_0-2$ and $\lambda=\rho(T(k,r,p_0))$. Then
$\rho(T(k-1,k-2,p))<\lambda-1/\lambda$.
\end{lemma}
\begin{proof}
Put $b=k-1$ and $\omega=r^2+p_0$. The trial vector equal to one on the clique, $r/b$ on the added
vertex and $1/b$ on the leaf when $p_0=1$,
has squared norm $k+\omega/b^2$ and adjacency quadratic form
$kb+2\omega/b$. Its Rayleigh quotient gives
$\lambda-b\ge b\omega/(kb^2+\omega)>\omega/[k(k+1)]$,
where the strict inequality follows from $\omega\le k^2+1<2k(k-1)$.
Set $y=b-1/b$, $\eta=\omega/[k(k+1)]$ and $\xi=y+\eta$. Since $\lambda>b$,
we have $\lambda-1/\lambda>\lambda-1/b=y+(\lambda-b)>\xi$.
By Lemma~\ref{lem:pendant-resolvent}, $y>\rho(K_k^-)$, and it
suffices to prove $f_{k,p}(\xi)>0$.

We have $u_k(y)=(1-1/b)^2$, $u_{k-1}(y)=u_k(y)+y+2<b+3$,
and $u_k'(y)=b+2-2/b>b+1$, so
$u_k(\xi)>u_k(y)+(b+1)\eta>0$.
Also $\xi(\xi+1)>y(y+1)>b^2>p$, since $b\ge7$ and $p\le2b+1$.
Using $u_{k-1}(x)=u_k(x)+x+2$ gives
\[
 f_{k,p}(\xi) =\bigl[\xi(\xi+1)-p\bigr]u_k(\xi)-p(\xi+2) >(b-1)^2-p(b+3)+\bigl[(b^2-p)(b+1)-p\bigr]\eta.
\]
For $b\ge7$, we have $(b-1)^2>3(b+3)$ and
\[
 \frac{(b^2-p)(b+1)-p}{(b+1)(b+2)}
 >\frac{(b+1)(b-3)}{b+2}>\frac{b+3}{3}.
\]
The last inequality is equivalent to
$2b^2-11b-15=(b-7)(2b+3)+6>0$.
Since $\eta=\omega/[(b+1)(b+2)]$, it follows that
\[
 f_{k,p}(\xi)>
 \frac{b+3}{3}(9-3p+\omega)
 =\frac{b+3}{3}\bigl((r-3)^2+6-2p_0\bigr)>0.
\]
Lemma~\ref{lem:pendant-resolvent} now yields
$\rho(T(k-1,k-2,p))<\xi<\lambda-1/\lambda$, as desired.
\end{proof}

\begin{theorem}\label{lc:thm:all-surplus}
Let $q\ge0$ be an integer, and let $G$ be a graph of maximum spectral radius in
$\mathcal C_q$. Then $G\cong G_q^\ast$.
\end{theorem}
\begin{proof}
For a graph $G\in\mathcal C_q$ of order $2h$ we have $e(G)=q+h$,
so Lemma~\ref{lem:hong} gives $\rho(G)^2\le2(q+h)-2h+1=2q+1$. A star has a perfect matching only when it is
$K_2$, so equality holds only for a complete graph of even order. This proves uniqueness whenever $G_q^\ast$ is complete.
Theorem~\ref{lc:thm:global-first} covers the graphs $K_a^\ast$, and
Lemma~\ref{lc:thm:q24} covers $q\le24$. The remaining parameters in
\eqref{lc:eq:target-ranges} have $r<k$, with even $k\ge8$ or odd $k\ge9$. The candidate $G_q^\ast=T(k,r,p_0)$ has order $n_0=k+1+p_0$ and
cyclomatic number $c_0=\binom{k-1}{2}+r-1$.
For these parameters,
\begin{equation}\label{lc:eq:param-gap}
 \binom{k-1}{2}-k-2r-p_0+2\ge0.
\end{equation}
Indeed, the left side is at least $(k-1)(k-8)/2$ for even $k$, and at
least $(k^2-9k+10)/2>0$ for odd $k$.

At the minimum order $n_0$, the odd-$k$ candidate $T(k,r,0)$ is
quasi-complete and is uniquely extremal by Theorem~\ref{thm:rowlinson}.
For even $k$, $c_0\ge4$ and $n_0=k+2\le c_0+1$.
Theorem~\ref{lc:lem:E} gives the unique extremal graph of that order
$D_{n_0,c_0}=T(k,r,1)$, which belongs to $\mathcal C_q$ by
\eqref{eq:surplus-candidate}.

Let $G\in\mathcal C_q$ have order $n=n_0+2j$ with $j\ge1$, and suppose
that $\rho(G)\ge\lambda=\rho(T(k,r,p_0))>k-1$. Since $e(G)=q+n/2$, the increase of $2j$ in order adds $j$ edges.
Thus $c=c(G)=c_0-j$.

Suppose first that $1\le j\le r-1$. Then $c\ge c_0-r+1=\binom{k-1}{2}
\ge4$, and $c+1-n=c_0+1-n_0-3j$ takes its smallest value at $j=r-1$.
That value is the left side of \eqref{lc:eq:param-gap}, so $n\le c+1$. Here $Q_c$ is $K_{k-1}$
together with a vertex adjacent to $r-1-j$ vertices of $K_{k-1}$
($Q_c=K_{k-1}$ if $j=r-1$), so $D_{n,c}=T(k,r-j,p_0+2j)$.
Theorem~\ref{lc:lem:E} and Lemma~\ref{lc:lem:near} give
$\rho(G)\le\rho(D_{n,c})<\lambda$, a contradiction.

Suppose next that $j\ge r$, and write $\ell$ for the number of leaves.
By Lemma~\ref{lem:general-leaves},
$(k-1)(k-2)<\rho(G)^2-\rho(G)\le2(c_0-j)+\ell$.
Substituting the value of $c_0$ yields $\ell\ge2j-2r+3$.
The graph $G'$ obtained by
deleting all leaves satisfies
\[
 |V(G')|\le\overline n=k+2r+p_0-2,\qquad
 c(G')\le\overline c=\binom{k-1}{2}-1.
\]
Attach leaves to $G'$ until its order is $\overline n$, and
then add edges until its cyclomatic number is $\overline c$; this is possible
because $|V(G')|\le\overline n$ and
$c(G')\le\overline c\le\binom{\overline n-1}{2}$, where the last inequality
follows from $\overline n\ge k$.
The resulting connected graph $G''$ has order $\overline n$ and
cyclomatic number $\overline c\ge4$, and $\overline n\le\overline c+1$ by
\eqref{lc:eq:param-gap}. Here $Q_{\overline c}=K_{k-1}^-$. In $D_{\overline n,\overline c}$
the universal vertex together with this copy of $K_{k-1}^-$ induces
$K_k^-$. The other $p=\overline n-k=2r+p_0-2$ vertices are leaves adjacent to the
universal vertex, so $D_{\overline n,\overline c}\cong T(k-1,k-2,p)$.
Theorem~\ref{lc:lem:E} and Lemma~\ref{lc:lem:far} give
\[
 \rho(G')\le\rho(G'')\le\rho(D_{\overline n,\overline c})
 <\lambda-1/\lambda.
\]
On the other hand, \eqref{lc:eq:all-leaves} gives
$\rho(G')\ge\rho(G)-1/\rho(G)\ge\lambda-1/\lambda$, a contradiction.
Thus every larger order is excluded.
\end{proof}

\begin{proof}[Proof of Theorem~\ref{thm:main}(i)]
For $q=m-\beta$, the inequality $m\le\binom{2\beta}{2}$ is equivalent
to $q\le2\beta(\beta-1)$, hence to $h_q\le\beta$.
Apply Theorem~\ref{lc:thm:all-surplus} and
Lemma~\ref{lem:surplus-reduction}. For any $m$-edge graph $G$ with
$\nu(G)\ge\beta$, they give $\rho(G)\le\rho(G_q^\ast)$, with equality if and only if
$G\cong G_q^\ast\cup(\beta-h_q)K_2$. This graph has matching number $\beta$.
\end{proof}

\begin{proof}[Proof of Theorem~\ref{thm:main}(ii)]
If $\binom{2\beta}{2}<m\le\binom{2\beta+1}{2}$, then $Q_m$ contains
$K_{2\beta}$ and has at most $2\beta+1$ vertices. Consequently
$\nu(Q_m)=\beta$. By Theorem~\ref{thm:rowlinson}, $Q_m$ is the unique
extremal graph up to isolated vertices.
\end{proof}

\section{The range \texorpdfstring{$m>\binom{2\beta+1}{2}$}{m > binomial(2 beta+1,2)}}\label{sec:high}
Ai, Lei, Ning and Shi \cite{aileiningshi2025} used the Kelmans transformation
to study connected graphs of fixed order with a forbidden matching.
Here we keep the number of edges fixed. We first allow $\nu(G)\le\beta$
and show that every extremal graph is a threshold graph.
We find a clique $S$ of order $s\le\beta$ such that all edges
of $G-S$ lie within a set of at most $2\beta+1-2s$ vertices. Comparing spectral radii excludes $1<s<\beta$. The cases
$s=1$ and $s=\beta$ yield $H_{\beta,m}$ and $L_{\beta,m}$, respectively.

\begin{proposition}\label{prop:stepwise}
After deletion of isolated vertices, every graph attaining
$\R_{\le}(m,\beta)$ is a connected threshold graph.
\end{proposition}
\begin{proof}
Let $G$ attain $\R_{\le}(m,\beta)$ and delete its isolated vertices.
Choose a component $H$ with $\rho(H)=\rho(G)$. If $v$ lies in another
component, then for any $u\in V(H)$ the graph $G_u^v$ is obtained by moving
all edges at $v$ to $u$. The resulting graph still has $m$ edges and
matching number at most $\beta$, but its component containing $H$
properly contains $H$ and hence has larger spectral radius. Thus $G$
is connected.

Let $\boldsymbol{x}$ be a unit Perron vector of $G$, and take distinct
vertices $u,v$ with $x_u\ge x_v$. Put $D=N_G(v)\setminus N_G[u]$.
If $D\ne\varnothing$, the change in the Rayleigh quotient at
$\boldsymbol{x}$ from $G$ to $G_u^v$ is
$2(x_u-x_v)\sum_{w\in D}x_w\ge0$. If the spectral radius stayed the
same, $\boldsymbol{x}$ would attain the maximum Rayleigh quotient for
the new graph as well. Its eigenvalue equation at $u$ would then have
the same left side and a right side larger by $\sum_{w\in D}x_w>0$.
Thus the spectral radius strictly increases, even if $x_u=x_v$
(see also \cite[Lemma~4.2]{liulaidas2019}). This contradicts maximality, since $G_u^v$ has the same size as $G$
and matching number at most $\nu(G)$.
Thus $N(v)\setminus\{u\}\subseteq N(u)\setminus\{v\}$.
Ordering the vertices by nonincreasing Perron coordinate therefore
shows that $G$ is a threshold graph.
\end{proof}

Fix a connected threshold graph $G$, and order its vertices
$v_1,\ldots,v_n$ so that
$N(v_j)\setminus\{v_i\}\subseteq N(v_i)\setminus\{v_j\}$ for $i<j$.
Let $a$ be the largest integer such that
$G[\{v_1,\ldots,v_a\}]$ is complete, and put $V_0=\{v_1,\ldots,v_a\}$.
An edge $v_iv_j$ with $a<i<j$
would force the first $a+1$ vertices to
induce a clique. Thus $V(G)\setminus V_0$ is independent. The
neighbours of any $w\notin V_0$ form an initial segment of $V_0$,
nonempty by connectedness. No such $w$ is adjacent to all of $V_0$:
the edge $v_aw$ would again force a clique on the first $a+1$
vertices. Hence $G[V_0]\cong K_a$ and $a$ is the clique number of $G$.

\begin{lemma}\label{matchingformula}
Let $G$ be a connected threshold graph with vertices $v_1,\ldots,v_n$
ordered so that $N(v_j)\setminus\{v_i\}\subseteq N(v_i)\setminus\{v_j\}$
for $i<j$. Let $a$ be the largest integer such that
$G[\{v_1,\ldots,v_a\}]$ is complete, and put $V_0=\{v_1,\ldots,v_a\}$.
Let $t$ be the maximum size of a matching between $V_0$ and $V(G)\setminus V_0$.
Then
\[
 t=\min_{0\le s\le a}\bigl(s+|\{w\notin V_0:d(w)>s\}|\bigr),\qquad
 \nu(G)=\left\lfloor\frac{a+t}{2}\right\rfloor.
\]
\end{lemma}
\begin{proof}
Let $G_0$ be the bipartite graph formed by the edges between $V_0$ and
$V(G)\setminus V_0$. For each $s$, the vertices $v_1,\ldots,v_s$ and all
vertices outside $V_0$ of degree exceeding $s$ form a vertex cover of $G_0$.
Conversely, given a vertex cover of $G_0$, let $s$ be the length of
the longest initial segment of $V_0$ contained in the cover. If $s<a$, then
$v_{s+1}$ is not in the cover, so every vertex outside $V_0$ of degree greater
than $s$, being adjacent to $v_{s+1}$, must belong to the cover.
If $s=a$, no vertex outside $V_0$ has degree greater than $s$.
This proves the first equality by K\H{o}nig's theorem \cite{szarnyas2020}.
A matching of $G_0$ with $t$ edges leaves $a-t$ vertices of $V_0$ unmatched,
so it extends to a matching of size
$t+\lfloor(a-t)/2\rfloor=\lfloor(a+t)/2\rfloor$. Conversely, a
matching with $j$ edges of $G_0$ uses at most $\lfloor(a-j)/2\rfloor$
edges inside $V_0$. Its size is at most $\lfloor(a+j)/2\rfloor\le
\lfloor(a+t)/2\rfloor$.
\end{proof}

\begin{lemma}\label{lem:barrier}
Let $G$ be a connected threshold graph with $m>\binom{2\beta+1}{2}$ edges
and $\nu(G)\le\beta$. Order its vertices $v_1,\ldots,v_n$ so that
$N(v_j)\setminus\{v_i\}\subseteq N(v_i)\setminus\{v_j\}$ for $i<j$.
Let $a$ be the largest integer such that
$G[\{v_1,\ldots,v_a\}]$ is complete, and put $V_0=\{v_1,\ldots,v_a\}$.
There exist an integer $1\le s\le\beta$ and a partition
$V(G)=S\cup R\cup U$ with the following properties.
\renewcommand{\theenumi}{\roman{enumi}}
\renewcommand{\labelenumi}{\textup{(\theenumi)}}
\begin{enumerate}
\item $S=\{v_1,\ldots,v_s\}$ is a clique;
\item every vertex of $S$ is adjacent to every vertex of $R$;
\item $|R|\leq2\beta+1-2s$;
\item $U$ is independent, has no neighbour in $R$, and the neighbourhood
      of each vertex in $U$ is an initial segment of $S$.
\end{enumerate}
\end{lemma}
\begin{proof}
Let $t$ be the maximum size of a matching between $V_0$ and its
complement, and choose $s$ attaining the minimum in Lemma~\ref{matchingformula}.
Since $\nu(G)\le\beta$, the lemma gives $a+t\le2\beta+1$.
If $s=0$, every vertex outside $V_0$ has positive degree by connectedness,
so $t=|V(G)\setminus V_0|$ and $|V(G)|=a+t\le2\beta+1$,
contradicting the size assumption. Also $s\leq t$ and $s\leq a$, so
$2s\leq a+t\leq2\beta+1$, and consequently $s\leq\beta$.
Let $S=\{v_1,\ldots,v_s\}$, let
$R=(V_0\setminus S)\cup\{w\notin V_0:d(w)>s\}$, and put
$U=\{w\notin V_0:d(w)\le s\}$. Then
$|R|=a-s+(t-s)=a+t-2s\leq2\beta+1-2s$.
The vertices outside $V_0$ are independent, and the neighbours of each of
them form an initial segment of $V_0$.
For a vertex of $U$ this segment has length at most $s$, so it lies in $S$.
For a vertex of $R\setminus V_0$ it has length greater than $s$, so it contains $S$.
Since $V_0$ is a clique, every vertex of $R$ is adjacent to all of $S$.
\end{proof}

In this partition, all edges except those inside $R$ have an endpoint in $S$. The next
inequality bounds $\rho(G)$ in terms of $s$, $|R|$ and the number
of edges of $G[R]$.
\begin{lemma}\label{lem:coronal}
Let $G$ be a connected graph with a vertex partition $S\cup R\cup U$.
Suppose $S$ induces a clique of order $s\ge1$, $S$ is complete to
$R$, and each vertex of $U$ has all its neighbours in $S$. Write
$r=|R|$, $e=e(G[R])$, $m=e(G)$ and $\lambda=\rho(G)$.
If $\lambda>r-1$, then
\begin{equation}\label{eq:coronal-C}
\lambda^2-(s-1)\lambda
 \leq m-\binom s2+
 e\left(\frac{2s}{\lambda-r+1}-1\right).
\end{equation}
\end{lemma}
\begin{proof}
For $G=K_1$ the assertion is immediate. Otherwise $\lambda>0$.
Normalize a positive Perron vector by $\sum_{u\in S}x_u^2=1$, and put
$\sigma=\sum_{u\in S}x_u$. Each $v\in R$ satisfies
$\lambda x_v=\sigma+\sum_{w\in N(v)\cap R}x_w$.
If $R$ is nonempty, its largest coordinate $x_*$ satisfies
$\lambda x_*\le\sigma+(r-1)x_*$. Since $\lambda>r-1$, all coordinates
on $R$ are at most $\sigma/(\lambda-r+1)$. Summing the equations over
$R$ gives
\begin{equation}\label{eq:coronal-C1}
 \lambda\sum_{v\in R}x_v
 =r\sigma+\sum_{v\in R}d_{G[R]}(v)x_v
 \le\left(r+\frac{2e}{\lambda-r+1}\right)\sigma .
\end{equation}
This also holds for $R=\varnothing$, when both sides are zero.
On $U$ we have $\lambda x_v=\sum_{u\in N(v)}x_u$.
Multiplying the equation at each $u\in S$ by $x_u$ and summing gives
\[
 \lambda=\sigma^2-1+\sigma\sum_{v\in R}x_v+
 \frac1\lambda\sum_{v\in U}\left(\sum_{u\in N(v)}x_u\right)^2.
\]
By Cauchy--Schwarz, $\sigma^2\le s$ and
$\bigl(\sum_{u\in N(v)}x_u\bigr)^2\le d(v)$ for $v\in U$. Combining these
bounds with \eqref{eq:coronal-C1} gives
\[
 \lambda^2-(s-1)\lambda\le sr+\frac{2se}{\lambda-r+1}+e(S,U).
\]
Since $m=\binom s2+sr+e+e(S,U)$, this is \eqref{eq:coronal-C}.
\end{proof}

When $s=\beta$, Lemma~\ref{lem:barrier} gives $|R|\le1$, so $S$ is a
vertex cover inducing a clique. Theorem~\ref{thm:clique-cover} determines the
best way to distribute a given number of edges from such a clique to its
complement. Its proof uses the following two bounds.
\Needspace{10\baselineskip}
\begin{lemma}\label{lem:rank-one}
Let $\boldsymbol{u}$ be a unit vector, $\alpha>0$, and $M$ a positive semidefinite
real symmetric matrix. Put $\sigma=\operatorname{tr}M$ and
$\delta=\sigma-\boldsymbol{u}^{\mathsf T}M\boldsymbol{u}$. Then
\begin{equation}\label{eq:cover-M}
\lambda_{\max}(\alpha\boldsymbol{u}\boldsymbol{u}^{\mathsf T}+M)
 \leq \frac{\alpha+\sigma+
 \sqrt{(\alpha+\sigma)^2-4\alpha \delta}}2.
\end{equation}
\end{lemma}
\begin{proof}
Put $B=[\sqrt\alpha\,\boldsymbol{u}\ \ M^{1/2}]$. The matrix on
the left of \eqref{eq:cover-M} is $BB^{\mathsf T}$. For a scalar $x$
and a vector $\boldsymbol y$, Cauchy--Schwarz and
$\lambda_{\max}(M)\le\sigma$ give
\[
 \|\sqrt\alpha\,x\boldsymbol u+M^{1/2}\boldsymbol y\|^2
 \le \alpha x^2+2\sqrt{\alpha(\sigma-\delta)}\,|x|\,\|\boldsymbol y\|
       +\sigma\|\boldsymbol y\|^2,
\]
since $\|M^{1/2}\boldsymbol u\|^2=\sigma-\delta$.
Maximizing over $x^2+\|\boldsymbol y\|^2=1$ bounds
$\lambda_{\max}(B^{\mathsf T}B)=\lambda_{\max}(BB^{\mathsf T})$
by the larger eigenvalue of the two-dimensional quadratic form on the right.
Its trace is $\alpha+\sigma$ and its determinant is $\alpha\delta$, as required. This also follows from Kittaneh's operator norm bound
\cite{kittaneh2002}.
\end{proof}

\begin{lemma}\label{lem:integer-gap}
Let $a\ge2$, $1\le c<a$ and $k\ge0$ be integers. If
$d_1,\dots,d_p\in\{1,\dots,a-1\}$ have sum $ak+c$, then
\begin{equation}\label{eq:cover-I}
 \sum_i d_i(a-d_i)\ge(a-c)(k+c).
\end{equation}
For $k=0$, equality holds if and only if $p=1$.
\end{lemma}
\begin{proof}
Write $\ell=a-1$ and $f(d)=d(a-d)$. If $k+c\ge\ell$, then
$\sum_i f(d_i)\ge\sum_i d_i=ak+c=(a-c)(k+c)+c(k+c-\ell)$,
which gives \eqref{eq:cover-I}.

Suppose $k+c<\ell$. Transferring one unit from a part $x$ to a part
$y$ with $x\le y<\ell$, and discarding a zero part if needed,
decreases $\sum_i f(d_i)$ by $2(y-x+1)$. Thus at a minimum at most one
part is smaller than $\ell$. Since $ak+c=k\ell+(k+c)$, the minimum
is $k\ell+f(k+c)$. Subtracting $(a-c)(k+c)$ gives
$k(\ell-k-c)\ge0$, as required.
Finally, for $k=0$ we have
$\sum_i f(d_i)-f(c)=2\sum_{i<j}d_i d_j$, proving the equality condition.
\end{proof}

Zhu, Fan and Lin \cite{zhufanlin2025} studied connected split graphs
with both part sizes fixed and with a restricted number of edges between
the parts. Here we fix the clique size and the number of edges between
the parts, and allow the independent set to have arbitrary size.
\begin{theorem}\label{thm:clique-cover}
Let $a\geq2$, and let $G$ be a simple graph with a vertex cover $C$
of size $a$ such that $G[C]\cong K_a$. Write
$e(G)=\binom a2+ab+c$ with integers $b\ge0$ and $0\le c<a$.
Then $\rho(G)\le\rho(L_{a,b}^{c})$.
Equality holds if and only if deleting all isolated vertices from $G$
gives $L_{a,b}^{c}$.
\end{theorem}
\begin{proof}
Delete isolated vertices, and write $L=L_{a,b}^{c}$.
Since $C$ is both a clique and a vertex cover, $G$ is connected and
$V(G)\setminus C$ is independent. If $ab+c=0$, then $G=K_a$ and the
result is immediate. Henceforth assume $ab+c>0$. Since $G$ is connected and properly
contains $K_a$, its spectral radius $\lambda=\rho(G)$ exceeds $a-1$.
Enumerate
$V(G)\setminus C=\{w_1,\ldots,w_p\}$, and let $\boldsymbol{z}_i\in\{0,1\}^a$
be the indicator vector of $N_G(w_i)\cap C$, with a fixed ordering
of $C$. Put $d_i=d_G(w_i)$.
Let $\boldsymbol{x}$ be the restriction of a positive Perron vector
to $C$. The Perron coordinate at $w_i$ is $\boldsymbol z_i^{\mathsf T}\boldsymbol x/\lambda$.
Since $A(G[C])=J_a-I_a$, substitution into the eigenvalue equations of $G$
at the vertices of $C$ gives $M_G(\lambda)\boldsymbol{x}=\lambda(\lambda+1)\boldsymbol{x}$, hence
\begin{equation}\label{eq:cover-V}
\lambda(\lambda+1)=\lambda_{\max}(M_G(\lambda)),\qquad
 M_G(\lambda)=\lambda J_a+\sum_i \boldsymbol{z}_i \boldsymbol{z}_i^{\mathsf T}.
\end{equation}
Here $M_G(\lambda)$ and $\boldsymbol{x}$ are entrywise positive, so the Perron--Frobenius
theorem identifies this eigenvalue as the largest.

First let $c=0$. The matrix $M_G(\lambda)$ in \eqref{eq:cover-V} is positive semidefinite with trace
$a\lambda+ab$, so
$\lambda(\lambda+1)\leq a\lambda+ab$, or
$\lambda^2-(a-1)\lambda\leq ab$.
For $K_a\vee bK_1$ all $b$ indicator vectors equal $\one$,
so equality holds in this quadratic bound. Since
$x^2-(a-1)x$ is strictly increasing on $[a-1,\infty)$, it follows
that $\lambda\le\rho(K_a\vee bK_1)$.
Equality requires $M_G(\lambda)$ to have rank one. Its column
space is spanned by $\one,\boldsymbol{z}_1,\ldots,\boldsymbol{z}_p$,
since it is the sum of the corresponding positive semidefinite
rank-one matrices. All nonzero $\boldsymbol{z}_i$ must therefore equal
$\one$, which gives exactly $K_a\vee bK_1$.

Suppose now $1\le c<a$, and let $b_0$ count the vertices outside $C$
adjacent to all of $C$. Since $ab_0\le ab+c<a(b+1)$,
we have $b_0\le b$; put $k=b-b_0\geq0$.
Combining the contributions of these $b_0$ vertices with $\lambda J_a$ gives
\[
 M_G(\lambda)=\alpha\boldsymbol{u}\boldsymbol{u}^{\mathsf T}+N,
 \quad \boldsymbol{u}=a^{-1/2}\one,\quad\alpha=a(\lambda+b_0),
 \quad N=\sum_{i:\,d_i<a}\boldsymbol{z}_i \boldsymbol{z}_i^{\mathsf T}.
\]
Then
\[
 \sigma:=\operatorname{tr}N=ak+c,\qquad
 \delta:=\sigma-\boldsymbol{u}^{\mathsf T}N\boldsymbol{u}
   =\frac1a\sum_{i:\,d_i<a}d_i(a-d_i).
\]
Set $\delta_c=c(a-c)/a$ and $\kappa=a\lambda+ab+c=\alpha+\sigma$.
Lemma~\ref{lem:integer-gap} gives $\delta\ge(1+k/c)\delta_c$.
Since $\lambda+b_0>a-1\ge c$ and $b=b_0+k$,
\begin{equation}\label{eq:cover-V1}
 \alpha\delta\ge a(\lambda+b_0)(1+k/c)\delta_c
 \ge a(\lambda+b)\delta_c.
\end{equation}
Indeed, $(\lambda+b_0)(1+k/c)-(\lambda+b)=k(\lambda+b_0-c)/c$,
which is positive when $k>0$. For $k=0$, Lemma~\ref{lem:integer-gap}
makes the first inequality strict unless just one vertex outside $C$
has degree less than $a$.

The bound in Lemma~\ref{lem:rank-one} has trace term $\alpha+\sigma=\kappa$
and decreases as $\alpha\delta$ increases. Thus \eqref{eq:cover-V1} gives
\begin{equation}\label{eq:cover-V2}
\lambda_{\max}(M_G(\lambda))
 \leq\frac{\kappa+\sqrt{\kappa^2-4a(\lambda+b)\delta_c}}2
 =\lambda_{\max}(M_L(\lambda)),
\end{equation}
where
$M_L(t)=(t+b)J_a+\boldsymbol{z}\boldsymbol{z}^{\mathsf T}$ and $\boldsymbol{z}$ is any indicator vector
of a $c$-element subset of $C$. For $t>0$, the two nonzero eigenvalues of
$M_L(t)$ are those of the Gram matrix of $\sqrt{t+b}\,\one$ and $\boldsymbol z$,
\begin{equation}\label{eq:gram-split}
 B(t)=\begin{pmatrix}a(t+b)&c\sqrt{t+b}\\ c\sqrt{t+b}&c\end{pmatrix}.
\end{equation}
Its trace is $a(t+b)+c$ and its determinant is $(t+b)c(a-c)$, giving
the last equality in \eqref{eq:cover-V2}.

For $t>0$, the function
\begin{equation}\label{eq:split-decreasing}
 h_L(t)=\lambda_{\max}\left(J_a+
             \frac{bJ_a+\boldsymbol{z}\boldsymbol{z}^{\mathsf T}}t\right)-(t+1)
\end{equation}
is strictly decreasing: its matrix term is nonincreasing in the
positive-semidefinite order, so its largest eigenvalue is
nonincreasing by \eqref{eq:rayleigh}, whereas $t+1$ is strictly increasing.
Its unique positive zero is $\rho(L)$, by \eqref{eq:cover-V} for $L$.
Equations \eqref{eq:cover-V} and \eqref{eq:cover-V2} give $h_L(\lambda)\geq0$, so
$\lambda\leq\rho(L)$.

If \eqref{eq:cover-V1} is strict, so is \eqref{eq:cover-V2},
and $\lambda<\rho(L)$. Thus equality requires $k=0$ and a single
vertex of degree $c$ outside $C$, besides the $b$ vertices adjacent
to all of $C$. This is precisely $L$.
\end{proof}

\begin{proposition}\label{poly}
Let $a\ge2$, $b\ge1$ and $0\le c<a$ be integers, and put
$\rho=\rho(L_{a,b}^{c})$. Define
\begin{equation}\label{P}
 P_{a,b,c}(z)=z(z+1)\{z^2-(a-1)z-ab-c\}+c(a-c)(z+b).
\end{equation}
For every real $z\ge a-1$,
$\operatorname{sgn}P_{a,b,c}(z)=\operatorname{sgn}(z-\rho)$.
\end{proposition}
\begin{proof}
Let $\mu_+\ge\mu_-$ be the eigenvalues of $B(z)$ in \eqref{eq:gram-split}.
For $c=0$, this gives $B(z)=\operatorname{diag}(a(z+b),0)$.
For all $0\le c<a$, we have $\mu_++\mu_-=a(z+b)+c$ and
$\mu_+\mu_-=(z+b)c(a-c)$. Also $\mu_-\le c$ since
the second diagonal entry of $B(z)$ is $c$. With $X=z(z+1)$ we obtain
\[
 (X-\mu_+)(X-\mu_-)=X^2-[a(z+b)+c]X+(z+b)c(a-c)=P_{a,b,c}(z).
\]
Since $X\ge a(a-1)>c\ge\mu_-$, only the factor $X-\mu_+$ can
change sign. By \eqref{eq:split-decreasing}, $X-\mu_+=-z h_L(z)$,
where $h_L$ is strictly decreasing on $(0,\infty)$ and vanishes at
$\rho$. This also holds at $c=0$ by taking $M_L(z)=(z+b)J_a$.
Consequently $P_{a,b,c}(z)$ has the sign of $z-\rho$.
\end{proof}

\begin{corollary}\label{identity}
Let $a\ge2$, $b\ge1$ and $0\le c<a$ be integers, and put
$\rho=\rho(L_{a,b}^{c})$. Then
\begin{equation}\label{identityeq}
\rho^2-(a-1)\rho
=ab+c-\frac{c(a-c)(\rho+b)}{\rho(\rho+1)}.
\end{equation}
For $c=0$ this gives $\rho^2-(a-1)\rho=ab$; for $c>0$,
$ab<\rho^2-(a-1)\rho<ab+c$.
In both cases,
\begin{equation}\label{eq:L-defect}
 0\le ab+c-[\rho^2-(a-1)\rho]<a/4.
\end{equation}
\end{corollary}
\begin{proof}
By Proposition~\ref{poly}, $P_{a,b,c}(\rho)=0$. Rearranging \eqref{P}
gives \eqref{identityeq}, including the case $c=0$. Suppose $c>0$.
The correction term in \eqref{identityeq} is positive, giving the upper
bound for $c>0$.
The lower bound follows since $L_{a,b}^{c}$ is connected and properly
contains $K_a\vee bK_1$, and $x^2-(a-1)x$ is increasing for $x\ge a-1$.
In particular, $\rho(\rho+1)-a(\rho+b)=\rho^2-(a-1)\rho-ab>0$.
Thus the correction term in \eqref{identityeq} is less than
$c(a-c)/a\le a/4$, proving \eqref{eq:L-defect}.
\end{proof}

We now compare $H_{\beta,m}$ and $L_{\beta,m}$. For a fixed integer $\beta\ge2$ and real $p>0$, put
\[
 f_p(x)=x^3-(2\beta-2)x^2-(2\beta-1+p)x+(2\beta-2)p.
\]
\begin{lemma}\label{lem:candidate-comparison}
For $2\le\beta\le4$ and every integer $m>\binom{2\beta+1}{2}$,
$\rho(H_{\beta,m})<\rho(L_{\beta,m})$.
For each integer $\beta\ge5$, there exists a unique integer $M_\beta$
such that, for every integer $m>\binom{2\beta+1}{2}$,
\[
 \begin{cases}
 \rho(H_{\beta,m})>\rho(L_{\beta,m}),&m<M_\beta,\\
 \rho(H_{\beta,m})<\rho(L_{\beta,m}),&m\ge M_\beta.
 \end{cases}
\]
\end{lemma}
\begin{proof}
Put $\tau=\binom{\beta}{2}$. Write $m=\tau+\beta b+c$ with
$0\le c<\beta$, and set $\lambda_H=\rho(H_{\beta,m})$, $\lambda_L=\rho(L_{\beta,m})$ and
$p=m-\binom{2\beta}{2}>0$. 
Normalize the Perron vector of $H_{\beta,m}$ to have entry $1$ at
the common neighbour of the $p$ leaves. Each leaf has entry $1/\lambda_H$.
The other $2\beta-1$ vertices of $K_{2\beta}$ have a common entry $y$ by symmetry.
Their eigenvalue equation is $\lambda_H y=1+(2\beta-2)y$. Thus the
equation at the common neighbour of the leaves reads
\[
 \lambda_H=\frac{2\beta-1}{\lambda_H-2\beta+2}+\frac{p}{\lambda_H},
\]
which gives $f_p(\lambda_H)=0$. Also $\lambda_H>2\beta-1$ because
$H_{\beta,m}$ properly contains $K_{2\beta}$. The function
\[
 \frac{f_p(x)}{x-2\beta+2}
 =x^2-p-\frac{(2\beta-1)x}{x-2\beta+2}
\]
is strictly increasing on $(2\beta-2,\infty)$. Consequently,
\begin{equation}\label{eq:cubic-sign}
 \operatorname{sgn} f_p(x)=\operatorname{sgn}(x-\lambda_H)
 \qquad(x>2\beta-2).
\end{equation}

The function $x^2-(\beta-1)x$ increases for $x\ge\beta-1$ and
equals $\beta(2\beta-1)$ at $x=2\beta-1$. If $b\le2\beta-2$, then
Corollary~\ref{identity} gives
$\lambda_L^2-(\beta-1)\lambda_L\le\beta b+c<\beta(2\beta-1)$,
so $\lambda_L<2\beta-1<\lambda_H$.
Suppose $b\ge2\beta$, and let $\theta$ be the positive root of
$\theta^2-(\beta-1)\theta=\beta b$. Then $\lambda_L\ge \theta>2\beta-1$, with the first inequality
strict when $c>0$. Using $p=\beta b+c-\beta(3\beta-1)/2$ gives
\begin{equation}\label{eq:candidate-split-test}
 f_p(\theta)=(\tau-c)(\theta-2\beta+2)+\beta(\beta-1)(b-2\beta).
\end{equation}
For $\beta\ge3$, $\tau-c\ge(\beta-1)(\beta-2)/2>0$, so $\lambda_H<\theta\le\lambda_L$.
For $\beta=2$, the assumption $m>10$ gives $b\ge5$. The second term in
\eqref{eq:candidate-split-test} is then positive and the first is nonnegative,
so $f_p(\theta)>0$ and $\lambda_H<\theta\le\lambda_L$.
Thus $\lambda_H<\lambda_L$ whenever
$b\ge2\beta$.

For $\beta=2,3$, the smallest allowed sizes are $11,22$, respectively,
giving $b\ge2\beta$ in both cases. For $\beta=4$, the only allowed
size with $b<8$ is $m=37$, giving $b=7$ and $c=3$. At $z=36/5$,
$f_9(z)=126/125>0$ and $P_{4,7,3}(z)=-1419/625<0$.
By \eqref{eq:cubic-sign} and Proposition~\ref{poly},
$\lambda_H<z<\lambda_L$.

Henceforth let $\beta\ge5$. It remains to compare the candidates
when $b=2\beta-1$, so $p=\tau+c$.
Dividing $P_{\beta,2\beta-1,c}$ by $f_{\tau+c}$ gives the quadratic remainder $\Phi_{\beta,c}$:
\begin{equation}\label{eq:candidate-remainder}
 \begin{aligned}
 \Phi_{\beta,c}(x)&=\tau(x-2\beta+2)(x+\beta)
                  -c^2(x+2\beta-1)+c(x+\beta),\\
 P_{\beta,2\beta-1,c}(x)&=(x+\beta)f_{\tau+c}(x)+\Phi_{\beta,c}(x).
 \end{aligned}
\end{equation}
Since $f_{\tau+c}(\lambda_H)=0$, Proposition~\ref{poly} shows that
$\lambda_H-\lambda_L$ has the sign of $\Phi_{\beta,c}(\lambda_H)$.

To locate the sign change, extend $\lambda_H$ to real $c\in[0,\beta]$
by defining $\lambda_H(c)$ as the unique root of $f_{\tau+c}$ in
$(2\beta-1,2\beta)$. Indeed, $f_{\tau+c}(x)/(x-2\beta+2)$ is
strictly increasing there and its endpoint values are $-(\tau+c)<0$
and $2\beta^2+\beta-(\tau+c)>0$.
Since this function has positive derivative in $x$, the implicit function
theorem shows that $\lambda_H(c)$ is differentiable in $c$.
Differentiating $f_{\tau+c}(\lambda_H(c))/(\lambda_H(c)-2\beta+2)=0$
with respect to $c$ gives
\[
 0<\lambda_H'(c)=\left(2\lambda_H(c)+
 \frac{(2\beta-1)(2\beta-2)}{(\lambda_H(c)-2\beta+2)^2}\right)^{-1}
 <\frac1{2\lambda_H(c)}.
\]
In particular $c\lambda_H'(c)<1$. For $c>0$, divide the remainder by the
positive factor $c(\lambda_H(c)+\beta)$ and write $\lambda_H=\lambda_H(c)$. This gives
\[
 D(c):=\frac{\Phi_{\beta,c}(\lambda_H)}{c(\lambda_H+\beta)}
 =\tau\frac{\lambda_H-2\beta+2}{c}+1-c-(\beta-1)\frac{c}{\lambda_H+\beta}.
\]
The ratio $(\lambda_H-2\beta+2)/c$ decreases strictly because
$c\lambda_H'(c)<1<\lambda_H-2\beta+2$. The ratio $c/(\lambda_H+\beta)$
increases strictly because $c\lambda_H'(c)<\lambda_H+\beta$.
Its coefficient is negative, so $D$ is strictly decreasing on $(0,\beta]$.
At $c=0$, \eqref{eq:candidate-remainder} gives $\Phi_{\beta,0}(\lambda_H(0))>0$.
At $c=1$, we have $\lambda_H(1)-2\beta+2>1$ and $\tau\ge1$, so
$D(1)=\tau(\lambda_H(1)-2\beta+2)-(\beta-1)/(\lambda_H(1)+\beta)>0$.

At the other endpoint, $c=\beta$, the expression for $P_{\beta,2\beta-1,c}(x)$ factors as
$x(x+1)(x^2-(\beta-1)x-2\beta^2)$.
If $\theta$ is the positive root of the quadratic factor, that is, the above $\theta$ for $b=2\beta$, then
\eqref{eq:candidate-split-test}, applied with $b=2\beta$ and $c=0$,
gives $f_{\tau+\beta}(\theta)=\tau(\theta-2\beta+2)>0$. Hence $\lambda_H(\beta)<\theta$ and
$\Phi_{\beta,\beta}(\lambda_H(\beta))=P_{\beta,2\beta-1,\beta}(\lambda_H(\beta))<0$.
Thus $D(\beta)<0$. Since $D(1)>0$ and $D$ is continuous and strictly
decreasing, it has a unique zero $\gamma_\beta\in(1,\beta)$.

Suppose $c=\gamma_\beta$ is an integer. Since $D(c)=0$, the number
$\lambda_H=\lambda_H(c)$ is a common root of the monic integer
polynomial $f_{\tau+c}$ and the quadratic $\Phi_{\beta,c}$.
Since $\lambda_H$ is an algebraic integer strictly between consecutive
integers, it is irrational. Its monic minimal polynomial over
$\mathbb Q$ divides both polynomials and has integer coefficients.
Irrationality gives degree at least two, and the quadratic remainder
gives degree at most two. The remainder has leading coefficient $\tau$, so the monic
minimal polynomial is $\Phi_{\beta,c}/\tau$.
The sum of the two roots of this quadratic is the integer
$\beta-2+c(c-1)/\tau$. Since $0<c(c-1)<\beta(\beta-1)=2\tau$,
this integer must be $\beta-1$. The roots of
$f_{\tau+c}$ sum to $2\beta-2$, so its remaining root must also be
$\beta-1$. This is impossible, since $p=\tau+c<\beta^2$ gives
$f_p(\beta-1)=(\beta-1)(p-\beta^2)<0$.
Thus $\gamma_\beta$ is not an integer. Define
\begin{equation}\label{eq:candidate-cutoff}
 M_\beta=\binom{\beta}{2}+\beta(2\beta-1)+\lceil \gamma_\beta\rceil.
\end{equation}
The sign change just proved, together with the comparisons for
$b\le2\beta-2$ and $b\ge2\beta$, gives the claimed comparison. Since $2\le\lceil\gamma_\beta\rceil\le\beta$, \eqref{eq:candidate-cutoff}
gives the bounds on $M_\beta$ in Theorem~\ref{thm:main}(iii)(b).
For $\beta\ge5$, the lower bound exceeds $\binom{2\beta+1}{2}+1$,
since the difference is $\beta(\beta-5)/2+1>0$. Thus both
$M_\beta-1$ and $M_\beta$ lie in the stated range, which proves uniqueness.

\end{proof}

For example, take $\beta=5$, $b=9$ and $c\in\{3,4\}$, so $m=55+c$.
Write $\lambda_H=\rho(H_{5,55+c})$. By \eqref{eq:candidate-remainder}, the derivative of $\Phi_{5,c}(x)$ is $20x-30+c-c^2>0$ on $[9,\infty)$.
At $c=3$, $\lambda_H>9$ gives $\Phi_{5,3}(\lambda_H)>\Phi_{5,3}(9)=20$.
At $c=4$, $f_{14}(19/2)=231/8>0$ gives $9<\lambda_H<19/2$, hence
$\Phi_{5,4}(\lambda_H)<\Phi_{5,4}(19/2)=-41/2$. Thus $\rho(H_{5,58})>\rho(L_{5,58})$ and
$\rho(H_{5,59})<\rho(L_{5,59})$, so $M_5=59$ by Lemma~\ref{lem:candidate-comparison}.

\begin{proof}[Proof of Theorem~\ref{thm:main}(iii)]
Choose a graph attaining $\R_{\le}(m,\beta)$. By Proposition~\ref{prop:stepwise},
deleting its isolated vertices gives a connected threshold graph $G$.
Write $\lambda=\rho(G)$ and $\lambda_L=\rho(L_{\beta,m})$. Both candidates are
feasible, so $\lambda\ge\lambda_L$ and $\lambda\ge\rho(H_{\beta,m})>2\beta-1$,
where the strict inequality follows from $K_{2\beta}\subsetneq H_{\beta,m}$.
Lemma~\ref{lem:barrier} gives a partition $S\cup R\cup U$
with $s=|S|\in\{1,\ldots,\beta\}$, $S$ a clique, $S$ complete to
$R$, $U$ independent with neighbours only in $S$, and
$r:=|R|\leq2\beta+1-2s$.
As $\lambda>2\beta-1\geq r-1$, Lemma~\ref{lem:coronal} gives
\begin{equation}\label{eq:high-H1}
\lambda^2-(s-1)\lambda
 \leq m-\binom s2+e(G[R])
       \left(\frac{2s}{\lambda-r+1}-1\right).
\end{equation}
Write $\eta=m-\binom\beta2$. By Corollary~\ref{identity},
\begin{equation}\label{eq:high-H3}
\eta-\frac\beta4<\lambda_L^2-(\beta-1)\lambda_L\le\eta.
\end{equation}
Moreover, $L_{\beta,m}$ properly contains $K_{\beta+1}$, so
$\lambda_L>\beta$.

Suppose that $2\leq s\leq\beta-1$, and put $d=\beta-s\geq1$.
Then $r\leq2d+1$ and
$e(G[R])\leq\binom{2d+1}{2}=d(2d+1)$.
Since $\lambda>2\beta-1$, we have
$\lambda-r+1>2s-1$. Therefore
\[
 e(G[R])\left(\frac{2s}{\lambda-r+1}-1\right)
 \leq\frac{e(G[R])}{2s-1}
 \leq\frac{d(2d+1)}{2s-1}\leq d^2,
\]
where the last inequality follows from
$2d+1\leq d(2s-1)$ for $s\geq2$ and $d\geq1$.
Substituting into \eqref{eq:high-H1} gives
\[
 \lambda^2-(\beta-1)\lambda \leq \eta+d\left(\frac{\beta+s-1}{2}+d-\lambda\right) <\eta-\frac{d(\beta+s-1)}2<\eta-\frac\beta4.
\]
The first strict inequality uses $\lambda>2\beta-1$, and the second
uses $d\ge1$. Combining this bound with \eqref{eq:high-H3} gives
$\lambda^2-(\beta-1)\lambda<\lambda_L^2-(\beta-1)\lambda_L$, contradicting
$\lambda\ge\lambda_L$, since $x^2-(\beta-1)x$ increases on $[\beta-1,\infty)$.
Thus $1<s<\beta$ is impossible.

Consider the endpoint $s=1$. By \eqref{eq:high-H3} and $\lambda_L>\beta$,
\[
 \lambda_L^2-m>(\beta-1)\lambda_L-\binom\beta2-\frac\beta4
 >\frac{\beta(2\beta-3)}4>0.
\]
Hence $\lambda^2\geq\lambda_L^2>m$. Inequality \eqref{eq:high-H1} now reads
\[
 \lambda^2\leq m+e(G[R])\left(\frac2{\lambda-r+1}-1\right).
\]
Consequently, $e(G[R])>0$ and
$2/(\lambda-r+1)-1>0$, so
$r>\lambda-1>2\beta-2$.
As $r\leq2\beta-1$, it follows that $r=2\beta-1$ and
$\lambda<2\beta$. Put $p=m-\binom{2\beta}{2}>0$.
Since $2/(\lambda-2\beta+2)-1>0$ and
$e(G[R])\leq\binom{2\beta-1}{2}$, we obtain
\[
 \lambda^2 \leq m+\binom{2\beta-1}{2} \left(\frac2{\lambda-2\beta+2}-1\right) =p+\frac{(2\beta-1)\lambda}{\lambda-2\beta+2}.
\]
Hence $\lambda-(2\beta-1)/(\lambda-2\beta+2)-p/\lambda\le0$.
Multiplication by $\lambda(\lambda-2\beta+2)>0$ gives $f_p(\lambda)\le0$.
By \eqref{eq:cubic-sign}, $\lambda\le\rho(H_{\beta,m})$.
Since $H_{\beta,m}$ is feasible, $\lambda=\rho(H_{\beta,m})$ and $f_p(\lambda)=0$.
Thus replacing $e(G[R])$ by $\binom{2\beta-1}{2}$ must give equality.
The coefficient $2/(\lambda-2\beta+2)-1$ is positive, so $e(G[R])=\binom{2\beta-1}{2}$. Hence
$G[R]\cong K_{2\beta-1}$. Every vertex of $U$ has a neighbour
by connectedness, and its only possible neighbour is the unique
vertex of $S$. Thus $G\cong H_{\beta,m}$.

Finally, if $s=\beta$, then $|R|\leq1$, so $R\cup U$ is independent
and $S$ is a vertex cover of size $\beta$ inducing a clique.
Theorem~\ref{thm:clique-cover} gives $\lambda\le\lambda_L$, so equality holds
and $G\cong L_{\beta,m}$. Thus every graph attaining $\R_{\le}(m,\beta)$
is one of the two candidates, up to isolated vertices.
By Lemma~\ref{lem:candidate-comparison}, their spectral radii are
strictly ordered as stated in Theorem~\ref{thm:main}(iii),
so exactly one candidate attains $\R_{\le}(m,\beta)$. It has matching
number $\beta$, hence $\R_{=}(m,\beta)=\R_{\le}(m,\beta)$. Every extremal graph
under the equality constraint therefore has the same structure.
\end{proof}

\begin{proof}[Proof of Corollary~\ref{cor:other-constraints}]
For $m\le\binom{2\beta+1}{2}$, the graph $Q_m$ has at most
$2\beta+1$ vertices, so $\nu(Q_m)\le\beta$, and
Theorem~\ref{thm:rowlinson} gives the statement for $\nu(G)\le\beta$. For larger $m$, the
proof of Theorem~\ref{thm:main}(iii) establishes the bound and the
equality cases for $\nu(G)\le\beta$.

For $\nu(G)\ge\beta$ and $m\le\binom{2\beta}{2}$, put $q=m-\beta$.
Then $h_q\le\beta$, and Theorem~\ref{lc:thm:all-surplus} and
Lemma~\ref{lem:surplus-reduction} give $G_q^\ast\cup(\beta-h_q)K_2$ as the unique extremal graph.
When $m>\binom{2\beta}{2}$, the graph $Q_m$ contains $K_{2\beta}$,
so $\nu(Q_m)\ge\beta$, and Theorem~\ref{thm:rowlinson} applies again.
\end{proof}

\section*{Declaration of Generative AI Use}
The authors used OpenAI Codex (GPT-6) to revise the exposition, locate
references, and prepare TikZ code for the graph diagrams. They also used
it to explore alternative proof steps and to check those steps and finite
spectral calculations.
The authors reviewed the AI-assisted material, revised it as needed, and
take full responsibility for the content of the article.

\end{document}